\pdfoutput=1
\documentclass[11pt,reqno]{amsart}

\usepackage[margin=1in]{geometry}
\usepackage{amsmath,amssymb,amsthm,mathtools}
\usepackage{microtype}
\usepackage{booktabs}
\usepackage{enumitem}
\usepackage[hidelinks]{hyperref}
\usepackage{placeins}
\usepackage{tikz}
\usetikzlibrary{arrows.meta,positioning,shapes.misc}
\numberwithin{equation}{section}

\theoremstyle{plain}
\newtheorem{theorem}{Theorem}[section]
\newtheorem{proposition}[theorem]{Proposition}
\newtheorem{lemma}[theorem]{Lemma}
\newtheorem{corollary}[theorem]{Corollary}
\newtheorem{definition}[theorem]{Definition}
\theoremstyle{remark}
\newtheorem{remark}[theorem]{Remark}

\newcommand{\F}{\mathbb{F}}
\newcommand{\Z}{\mathbb{Z}}
\newcommand{\AGL}{\mathrm{AGL}}

\newcommand{\GR}{\mathrm{GR}}
\newcommand{\Aut}{\operatorname{Aut}}

\newcommand{\ord}{\operatorname{ord}}
\newcommand{\lcm}{\operatorname{lcm}}
\newcommand{\id}{\mathrm{id}}

\title[Chiral Polyhedra from Affine Groups over Residue Rings]{Chiral Polyhedra from Subgroups of $\AGL(1, \Z/p^m\Z)$}
\author[Y.F. Shen]{Yufeng Shen}
\address{School of Mathematics and Statistics, Xi'an Jiaotong University, Xi'an, Shaanxi 710049, China}
\email{y.f.shen0710@gmail.com}
\date{\today}

\begin{document}

\begin{abstract}

We classify all abstract chiral polytopes whose automorphism groups are isomorphic to subgroups of $\AGL(1, \Z/p^m\Z)$ for a prime $p$ and an integer $m \ge 1$. Every such polytope has rank $3$. For odd primes $p$, we determine all chiral subgroups, their self-duality types, and the exact numbers of isomorphism and duality classes. Alongside lifts of prime-field realizations, a $p$-adic family of tight non-self-dual chiral polyhedra arises for $m \ge 2$. In particular, $\AGL(1, \Z/3^m\Z)$ occurs for every $m \ge 2$, and chiral subgroups with nontrivial center appear whenever $m \ge 3$. For $p = 2$, the full group $\AGL(1, \Z/2^m\Z)$ never occurs. Chiral subgroups exist if and only if $m \ge 5$, and up to duality they form two disjoint families of tight non-self-dual $2$-group polyhedra. This coincides with Cunningham's classification of tight chiral polyhedra. Finally, we determine all integers $n \ge 2$ for which $\AGL(1, \Z/n\Z)$ is the automorphism group of a chiral polyhedron.
\end{abstract}

\maketitle
\section{Introduction}\label{sec1:intro}
\begin{figure}[ht]
    \centering
    \includegraphics[width=0.5\linewidth]{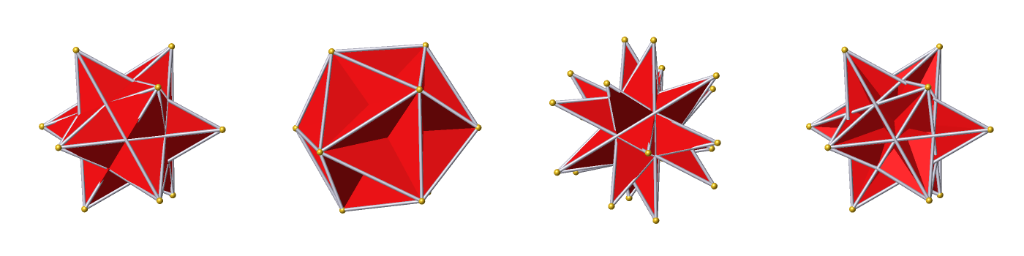}
    \caption{The four Kepler--Poinsot polyhedra.}
    \label{fig:kepler}
\end{figure}

Abstract polytopes are combinatorial structures with properties that generalise those of classical polytopes, see Figure~\ref{fig:kepler} for some examples. In many ways they are more fascinating than convex polytopes and tessellations. A central problem in the theory of abstract polytopes is to classify all pairs $(\mathcal{P}, G)$, where $\mathcal{P}$ is an abstract chiral polytope and $G = \Gamma(\mathcal{P})$ is its full automorphism group. For non-abelian finite simple groups, the rank-$3$ case (chiral polyhedra) was resolved by Leemans and Liebeck \cite{LL2017}, who showed that every finite simple group occurs except $\mathrm{PSL}(2, q)$, $\mathrm{PSL}(3, q)$, $\mathrm{PSU}(3, q)$, and $A_7$. By contrast, chiral polytopes with solvable automorphism groups are remarkably rare in proportion to the number of finite solvable groups \cite{ConderCensus,KFHLQ2025}. In particular, Schulte and Weiss \cite[Problem~30]{SW2006} highlighted groups of orders $2^n$ and $2^n p$ as especially challenging, stimulating a growing body of work on chiral polytopes with $2$-group, $2p^m$-group, and metabelian automorphism groups; see, for example, \cite{CFH2021,Cunningham2018,HZG2024,KFHLQ2025,Zhang2023b}.

Among solvable groups, one-dimensional affine groups $\AGL(1, R) = R \rtimes R^\times$ over finite commutative rings form a natural bridge between classical rotary maps and chiral $2$-groups and $2p^m$-groups. Over finite fields $\F_q$, chiral realizations of $\AGL(1, \F_q)$ trace back to Heffter \cite{Heffter1898}, Biggs \cite{Biggs1971}, and James and Jones \cite{JJ1985}. A polytopal study of $\AGL(1, \F_q)$ for odd $q \neq 3$ was recently carried out by Angelone and Schulte \cite{AngeloneSchulte2026}, and all chiral subgroups of $\AGL(1, \F_q)$ in both characteristics were classified in \cite{Shen2026}.

In this paper, we replace $\F_q$ by a prime-power residue ring $\Z/p^m\Z$ ($p$ prime, $m \ge 1$) and classify all abstract chiral polytopes whose automorphism groups are isomorphic to subgroups of $\AGL(1, \Z/p^m\Z)$. When $m \ge 2$, the presence of zero divisors changes the affine geometry in fundamental ways. Over a field, every non-translation $(t, \gamma)$ ($\gamma \neq 1$) fixes a unique point and has order $\ord(\gamma)$. Over $\Z/p^m\Z$, whenever $\gamma \equiv 1 \pmod p$, the element $1 - \gamma$ is non-invertible. Hence an affine map may fix no point, its order can lift $p$-adically above $\ord(\gamma)$, and chiral subgroups need no longer be centerless. When $p = 2$ and $m \ge 3$, the unit group $(\Z/2^m\Z)^\times \cong C_2 \times C_{2^{m-2}}$ also ceases to be cyclic, introducing a Frattini obstruction for the full group.

Our main results completely determine the rank, structure, self-duality types (in the sense of Hubard and Weiss \cite{HW2005}), and exact isomorphism and duality counts of all chiral polytopes arising from subgroups of $\AGL(1, \Z/p^m\Z)$. Every such polytope has rank $3$. For odd primes $p$, alongside lifts of prime-field realizations, a $p$-adic family of tight non-self-dual chiral polyhedra of order $2p^{m-s+r}$ emerges for $m \ge 2$. In particular, although $\AGL(1, \F_3) \cong S_3$ admits no chiral polyhedron, the full group $\AGL(1, \Z/3^m\Z)$ occurs for every $m \ge 2$, and non-centerless chiral subgroups arise whenever $m \ge 3$. For $p = 2$, the full group $\AGL(1, \Z/2^m\Z)$ never occurs, while chiral subgroups appear if and only if $m \ge 5$, partitioning up to duality into two disjoint families of tight non-self-dual $2$-group polyhedra. Combining these prime-power results with the Chinese remainder theorem and the parallel product construction \cite{BJS2011}, we also determine all composite moduli $n \ge 2$ for which $\AGL(1, \Z/n\Z)$ is the automorphism group of a chiral polyhedron.

The paper is organised as follows. In Section~\ref{sec2:prelim}, we recall the necessary background on abstract chiral polytopes, rotation pairs, and self-duality. In Section~\ref{sec3:rank}, we analyse fixed points and element orders in $\AGL(1, \Z/p^m\Z)$ and prove that every chiral realization has rank $3$. Section~\ref{sec4:odd} classifies all chiral polyhedra arising from normal and arbitrary subgroups of $\AGL(1, \Z/p^m\Z)$ for odd primes $p$. Section~\ref{sec5:two} treats the dyadic group $\AGL(1, \Z/2^m\Z)$ and establishes the threshold $m = 5$ together with its two $2$-group families. Finally, Section~\ref{sec6:composite} determines all chiral moduli $n \ge 2$ for $\AGL(1, \Z/n\Z)$ and concludes with explicit genus formulas and tables of small realizations.

\section{Preliminaries on Chiral Polyhedra}\label{sec2:prelim}
\begin{figure}[htbp]
\centering
\begin{tikzpicture}[
  scale=0.80,
  transform shape,
  >=Stealth,
  posetnode/.style={
    rounded rectangle,
    draw=black!85,
    fill=white,
    line width=0.7pt,
    minimum width=0.82cm,
    minimum height=0.56cm,
    inner sep=2pt,
    font=\normalsize
  },
  posetedge/.style={draw=black!80, line width=0.6pt}
]
  \begin{scope}[shift={(-5.4, 1.35)}, scale=1.05]
    \coordinate (A) at (0.05, 1.65);
    \coordinate (D) at (-1.35, -0.35);
    \coordinate (C) at (0.65, -0.45);
    \coordinate (B) at (1.45, 0.00);
    \coordinate (E) at (-0.45, 0.08);
    \draw[gray!65, line width=0.9pt] (A) -- (E);
    \draw[gray!65, line width=0.9pt] (E) -- (B);
    \draw[gray!65, line width=0.9pt] (E) -- (D);
    \draw[black, line width=1.1pt, line join=round] (A) -- (D) -- (C) -- (B) -- (A) -- (C);
    \node[above=1pt] at (A) {$A$};
    \node[right=1pt] at (B) {$B$};
    \node[below=2pt] at (C) {$C$};
    \node[below left=0pt] at (D) {$D$};
    \node[above left=-1pt] at (E) {$E$};
    \node[above right=0pt] at (0.78, 0.85) {$f$};
    \node[right=0pt] at (0.36, 0.56) {$g$};
    \node[above left=0pt] at (-0.68, 0.68) {$h$};
    \node[right=0pt] at (-0.25, 0.82) {$j$};
    \node[above=0pt] at (0.58, 0.10) {$k$};
    \node[below right=-1pt] at (1.06, -0.22) {$l$};
    \node[below=1pt] at (-0.38, -0.40) {$m$};
    \node[above left=-1pt] at (-0.84, -0.20) {$n$};
  \end{scope}

  \begin{scope}[shift={(-5.4, -1.75)}, scale=1.05]
    \coordinate (A2) at (0.05, 1.65);
    \coordinate (D2) at (-1.35, -0.35);
    \coordinate (C2) at (0.65, -0.45);
    \coordinate (B2) at (1.45, 0.00);
    \fill[gray!14] (A2) -- (D2) -- (C2) -- cycle;
    \fill[gray!42] (A2) -- (C2) -- (B2) -- cycle;
    \draw[black, line width=1.1pt, line join=round] (A2) -- (D2) -- (C2) -- (B2) -- (A2) -- (C2);
    \node at (-0.15, 0.28) {$\boldsymbol{R}$};
    \node at (0.76, 0.20) {$\boldsymbol{Q}$};
    \draw[<-, line width=0.8pt] (0.78, 0.72) .. controls (1.02, 0.90) and (1.08, 1.10) .. (1.04, 1.24);
    \node[above=0pt] at (1.04, 1.24) {$\boldsymbol{P}$};
    \draw[<-, line width=0.8pt] (-0.70, 0.60) .. controls (-0.98, 0.76) and (-1.04, 0.96) .. (-1.00, 1.12);
    \node[above=0pt] at (-1.00, 1.12) {$\boldsymbol{S}$};
    \draw[<-, line width=0.8pt] (-0.42, -0.42) .. controls (-0.48, -0.64) and (-0.48, -0.78) .. (-0.40, -0.88);
    \node[right=1pt] at (-0.40, -0.84) {$\boldsymbol{T}$};
  \end{scope}

  \begin{scope}[shift={(0.2, 0)}]
    \node[posetnode] (Pi) at (1.35, 2.8) {$\Pi$};
    \node[posetnode] (P) at (-1.55, 1.45) {$\boldsymbol{P}$};
    \node[posetnode] (Q) at (-0.40, 1.45) {$\boldsymbol{Q}$};
    \node[posetnode] (R) at ( 0.75, 1.45) {$\boldsymbol{R}$};
    \node[posetnode] (S) at ( 1.90, 1.45) {$\boldsymbol{S}$};
    \node[posetnode] (T) at ( 3.65, 1.45) {$\boldsymbol{T}$};
    \node[posetnode] (f) at (-2.75, 0.0) {$f$};
    \node[posetnode] (g) at (-1.58, 0.0) {$g$};
    \node[posetnode] (h) at (-0.41, 0.0) {$h$};
    \node[posetnode] (j) at ( 0.76, 0.0) {$j$};
    \node[posetnode] (k) at ( 1.93, 0.0) {$k$};
    \node[posetnode] (l) at ( 3.10, 0.0) {$l$};
    \node[posetnode] (m) at ( 4.27, 0.0) {$m$};
    \node[posetnode] (n) at ( 5.44, 0.0) {$n$};
    \node[posetnode] (vA) at (-0.95, -1.45) {$A$};
    \node[posetnode] (vB) at ( 0.80, -1.45) {$B$};
    \node[posetnode] (vC) at ( 1.95, -1.45) {$C$};
    \node[posetnode] (vD) at ( 3.10, -1.45) {$D$};
    \node[posetnode] (vE) at ( 4.25, -1.45) {$E$};
    \node[posetnode] (empty) at (1.35, -2.8) {$\varnothing$};

    \foreach \X in {P,Q,R,S,T} {\draw[posetedge] (Pi) -- (\X);}
    \foreach \e in {f,j,k} {\draw[posetedge] (P) -- (\e);}
    \foreach \e in {f,g,l} {\draw[posetedge] (Q) -- (\e);}
    \foreach \e in {g,h,m} {\draw[posetedge] (R) -- (\e);}
    \foreach \e in {h,j,n} {\draw[posetedge] (S) -- (\e);}
    \foreach \e in {k,l,m,n} {\draw[posetedge] (T) -- (\e);}
    \foreach \v in {vA,vB} {\draw[posetedge] (f) -- (\v);}
    \foreach \v in {vA,vC} {\draw[posetedge] (g) -- (\v);}
    \foreach \v in {vA,vD} {\draw[posetedge] (h) -- (\v);}
    \foreach \v in {vA,vE} {\draw[posetedge] (j) -- (\v);}
    \foreach \v in {vB,vE} {\draw[posetedge] (k) -- (\v);}
    \foreach \v in {vB,vC} {\draw[posetedge] (l) -- (\v);}
    \foreach \v in {vC,vD} {\draw[posetedge] (m) -- (\v);}
    \foreach \v in {vD,vE} {\draw[posetedge] (n) -- (\v);}
    \foreach \v in {vA,vB,vC,vD,vE} {\draw[posetedge] (\v) -- (empty);}
  \end{scope}
\end{tikzpicture}
\caption{A square-based pyramid and the Hasse diagram of its face poset.}
\label{fig:pyramid-hasse}
\end{figure}
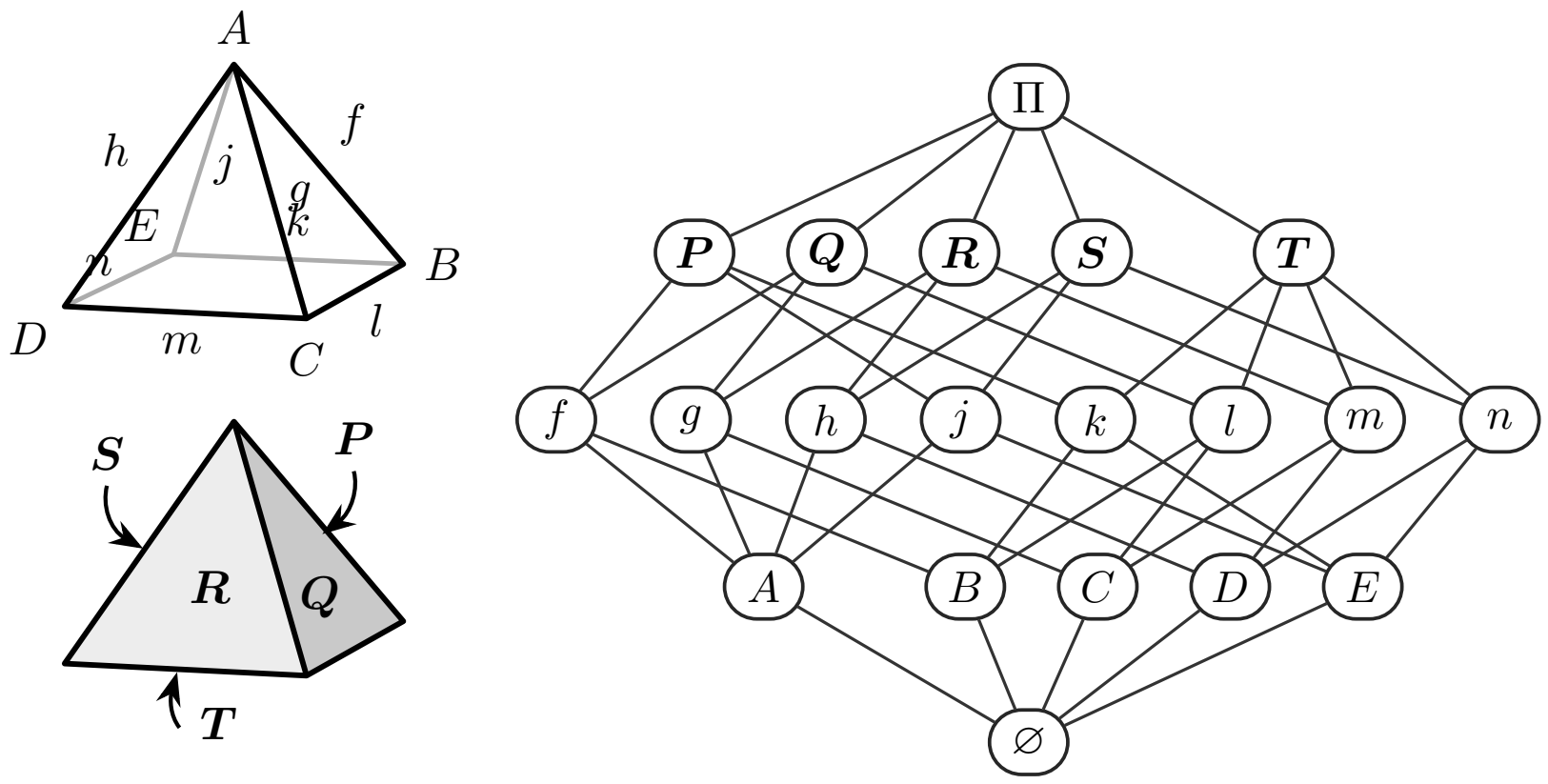

We adopt the standard terminology of abstract polytopes from \cite[Chapter~2]{MS2002} and \cite{SW1991}, and refer to \cite{HW2005,Pellicer2025} for self-duality of chiral polytopes. Throughout, all polytopes are assumed to be finite. Recall that an \emph{abstract $n$-polytope} $\mathcal{P}$ is a strongly flag-connected ranked poset with ranks $-1, 0, \dots, n$, unique least and greatest faces $F_{-1}$ and $F_n$, and the diamond property. That is, for every \emph{flag} $\Phi$, which is a maximal chain, and each $0 \le j \le n - 1$, there is a unique \emph{$j$-adjacent} flag $\Phi^j$ differing from $\Phi$ only in its $j$-face. Polytopes of rank $3$ are called \emph{polyhedra}, with faces of ranks $0$, $1$, and $2$ called vertices, edges, and faces. A polyhedron whose faces are $r$-gons and whose vertex-figures are $s$-gons has \emph{Schl\"afli type} $\{r, s\}$. The face poset of a square-based pyramid via its Hasse diagram is illustrated in Figure~\ref{fig:pyramid-hasse}.

The automorphism group $\Gamma(\mathcal{P})$ acts freely on the set of flags $\mathcal{F}(\mathcal{P})$ and commutes with flag adjacencies. A polytope $\mathcal{P}$ is \emph{regular} if $\Gamma(\mathcal{P})$ is transitive on $\mathcal{F}(\mathcal{P})$, and \emph{chiral} if $\Gamma(\mathcal{P})$ has two flag orbits with adjacent flags always lying in opposite orbits. Since every polytope of rank $1$ or $2$ is regular, chirality occurs only in rank $n \ge 3$. A finite chiral polyhedron $\mathcal{P}$ of type $\{r, s\}$ satisfies $|\Gamma(\mathcal{P})| \ge rs$, and is called \emph{tight} when equality holds \cite{Cunningham2018}.

Let $\mathcal{P}$ be a chiral $n$-polytope ($n \ge 3$) with a fixed base flag $\Phi = (F_{-1}, F_0, \dots, F_n)$. Then $\Gamma(\mathcal{P})$ is generated by its \emph{distinguished generators} $\sigma_1, \dots, \sigma_{n-1}$, uniquely defined by $\sigma_i(\Phi) = (\Phi^{i-1})^i$ for $1 \le i \le n - 1$. As established in \cite{SW1991}, these generators satisfy $\langle \sigma_i \rangle \cap \langle \sigma_{i+1} \rangle = \{1\}$ for $1 \le i \le n - 2$, and for every $1 \le i < j \le n - 1$ the product $w_{i,j} := \sigma_i \sigma_{i+1} \cdots \sigma_j$ maps $\Phi$ to $(\Phi^{i-1})^j \neq \Phi$ and satisfies $w_{i,j}^2 = 1$; since $\Gamma(\mathcal{P})$ acts freely on $\mathcal{F}(\mathcal{P})$, each $w_{i,j}$ is an involution:
\begin{equation}\label{eq:wij}
    \ord(\sigma_i \sigma_{i+1} \cdots \sigma_j) = 2 \qquad (1 \le i < j \le n - 1).
\end{equation}

\begin{lemma}[{\cite{SW1991}}]\label{lem:no-inv-gen}
Let $\mathcal{P}$ be a finite chiral $n$-polytope with distinguished generators $\sigma_1, \dots, \sigma_{n-1} \in \Gamma(\mathcal{P})$. Then $\ord(\sigma_k) \ge 3$ for every $1 \le k \le n - 1$. In particular, $\Gamma(\mathcal{P})$ cannot be abelian.
\end{lemma}

In rank $3$, an ordered generating pair $(x, y)$ of a finite group $G$ is called a \emph{rotary pair} of type $\{r, s\}$ ($r, s \ge 3$) if
\begin{equation}\label{eq:pair-conds}
    \ord(x) = r, \qquad \ord(y) = s, \qquad \ord(xy) = 2, \qquad \langle x \rangle \cap \langle y \rangle = \{1\}.
\end{equation}

We call $(x, y)$ a \emph{chiral generating pair} if, in addition, $G$ admits no automorphism inverting both $x$ and $y$. Recall also that a self-dual chiral polytope is \emph{properly self-dual} if its self-dualities preserve each flag orbit, and \emph{improperly self-dual} if they swap the two orbits \cite[Lemma~3.1]{HW2005}; otherwise it is \emph{non-self-dual}. Combining \cite[Theorem~1]{SW1991} with \cite[Theorems~3.1 and~3.5]{HW2005} gives the following group-theoretic criteria.

\begin{lemma}\label{lem:rank3-dict}
Let $G$ be a finite group and let $r, s \ge 3$.
\begin{enumerate}[label=\textup{(\alph*)}]
    \item Every rotary pair $(x, y)$ of $G$ of type $\{r, s\}$ determines a polyhedron $\mathcal{P}(G; x, y)$ of type $\{r, s\}$. It is chiral with $\Gamma(\mathcal{P}) \cong G$ precisely when $(x, y)$ is a chiral generating pair (and directly regular with rotation subgroup $G$ otherwise), and every finite chiral polyhedron arises in this way. Moreover, $\mathcal{P}(G; x, y)$ is tight if and only if $G = \langle x \rangle \langle y \rangle$ (equivalently, $|G| = rs$).
    \item Two chiral generating pairs $(x, y)$ and $(x', y')$ of $G$ yield isomorphic polyhedra if and only if $(x', y')$ or $((x')^{-1}, (y')^{-1})$ lies in the $\Aut(G)$-orbit of $(x, y)$; they yield dual polyhedra if and only if $((y')^{-1}, (x')^{-1})$ or $(y', x')$ lies in the $\Aut(G)$-orbit of $(x, y)$.
    \item In particular, $\mathcal{P}(G; x, y)$ is properly self-dual if and only if $(y^{-1}, x^{-1}) \in \Aut(G)\cdot(x, y)$, and improperly self-dual if and only if $(y, x) \in \Aut(G)\cdot(x, y)$.
\end{enumerate}
\end{lemma}

A finite chiral polyhedron $\mathcal{P}$ of type $\{r, s\}$ with automorphism group $G = \Gamma(\mathcal{P})$ defines a map on a connected closed orientable surface with $|G|/s$ vertices, $|G|/2$ edges, and $|G|/r$ faces. By Euler's formula, its underlying surface has genus
\begin{equation}\label{eq:genus}
    g(\mathcal{P}) = 1 + \frac{|G|}{4}\left(1 - \frac{2}{r} - \frac{2}{s}\right).
\end{equation}

\section{The Affine Group \texorpdfstring{$\AGL(1, \Z/p^m\Z)$}{AGL(1, Z/p\^{}m Z)} and Rank Restriction}\label{sec3:rank}

\begin{definition}\label{def:agl}
For an integer $n \ge 2$, the \emph{one-dimensional affine group} over the residue ring $\Z/n\Z$ is the semidirect product
\[
    \AGL(1, \Z/n\Z) := (\Z/n\Z) \rtimes (\Z/n\Z)^\times,
\]
whose elements are ordered pairs $(t, \gamma)$ with $t \in \Z/n\Z$ and $\gamma \in (\Z/n\Z)^\times$, acting on $\Z/n\Z$ by $(t, \gamma) \cdot z = \gamma z + t$.
\end{definition}

Under composition of affine maps, multiplication, inversion, and positive powers in $\AGL(1, \Z/n\Z)$ are given by
\begin{equation}\label{eq:agl-mult}
    (t_1, \gamma_1)(t_2, \gamma_2) = (t_1 + \gamma_1 t_2,\, \gamma_1\gamma_2), \qquad (t, \gamma)^{-1} = (-\gamma^{-1}t,\, \gamma^{-1}), \qquad (t, \gamma)^j = \big(t S_j(\gamma),\, \gamma^j\big),
\end{equation}
where $S_j(\gamma) := \sum_{i=0}^{j-1} \gamma^i$ for $j \ge 1$. The \emph{translation subgroup}
\[
    T := \Z/n\Z \times \{1\} \cong C_n
\]
is a normal abelian subgroup of $\AGL(1, \Z/n\Z)$, and the \emph{canonical projection}
\[
    \pi : \AGL(1, \Z/n\Z) \longrightarrow (\Z/n\Z)^\times, \qquad \pi(t, \gamma) = \gamma,
\]
is a surjective homomorphism with kernel $T$. Conjugation by $(c, \lambda) \in \AGL(1, \Z/n\Z)$ acts according to
\begin{equation}\label{eq:agl-conj}
    (c, \lambda)(t, \gamma)(c, \lambda)^{-1} = \big(\lambda t + c(1 - \gamma),\, \gamma\big).
\end{equation}

Now let $n = p^m$ be a prime power ($p$ prime, $m \ge 1$). For a nonzero integer $j$, let $v_p(j) \ge 0$ denote its $p$-adic valuation. For a residue $a \in \Z/p^m\Z$, we use the same symbol $v_p(a) \in \{0, 1, \dots, m\}$ for its truncated $p$-adic valuation, with $v_p(0) = m$. To compute orders of affine elements, we need the valuation of $S_j(\gamma)$ in $\Z/p^m\Z$. If $\gamma = 1$, then $S_j(1) = j$ and trivially $v_p(S_j(1)) = \min(v_p(j), m)$. Suppose instead that $\gamma \neq 1$, and either $p$ is odd with $\gamma \equiv 1 \pmod p$, or $p = 2$ with $\gamma \equiv 1 \pmod 4$. Lifting $\gamma$ to an integer $\tilde{\gamma} \neq 1$, the classical lifting-the-exponent lemma gives $v_p(\tilde{\gamma}^j - 1) = v_p(\tilde{\gamma} - 1) + v_p(j)$ for every $j \ge 1$. Dividing by $\tilde{\gamma} - 1$ and reducing modulo $p^m$ again yields
\begin{equation}\label{eq:lte}
    v_p(S_j(\gamma)) = \min\big(v_p(j),\, m\big) \qquad (j \ge 1).
\end{equation}

\begin{lemma}\label{lem:fixed-point}
Let $p$ be a prime, let $m \ge 1$, and let $g = (t, \gamma) \in \AGL(1, \Z/p^m\Z)$.
\begin{enumerate}[label=\textup{(\alph*)}]
    \item The element $g$ fixes at least one point $z_0 \in \Z/p^m\Z$ if and only if $v_p(t) \ge v_p(1 - \gamma)$. In that case, $g$ is conjugate via $(-z_0, 1) \in T$ to $(0, \gamma)$ and has order $\ord_{p^m}(\gamma)$. Moreover, the fixed point $z_0 = t(1 - \gamma)^{-1}$ is unique when $v_p(1 - \gamma) = 0$.
    \item Suppose that $v_p(t) < v_p(1 - \gamma)$, so that $g$ fixes no point of $\Z/p^m\Z$. If $p = 2$, $m \ge 2$, and $\gamma \equiv -1 \pmod 4$, then $\ord(g) = 2^{m + 1 - v_2(1 + \gamma)}$. Otherwise, $\ord(g) = p^{m - v_p(t)}$. Moreover, if $\ord(g) \ge 3$, then $(p^{m-1}, 1) \in \langle g \rangle$.
\end{enumerate}
\end{lemma}

\begin{proof}
A residue $z_0 \in \Z/p^m\Z$ satisfies $\gamma z_0 + t \equiv z_0 \pmod{p^m}$ if and only if $(1 - \gamma)z_0 \equiv t \pmod{p^m}$. This congruence has a solution in $\Z/p^m\Z$ precisely when $v_p(t) \ge v_p(1 - \gamma)$, and the solution is unique when $1 - \gamma$ is invertible. Whenever such a $z_0$ exists, \eqref{eq:agl-conj} gives $(-z_0, 1)(t, \gamma)(z_0, 1) = (0, \gamma)$, which proves~(a).

For (b), put $s := v_p(t) < v_p(1 - \gamma)$. Then $0 \le s \le m - 1$ and $v_p(1 - \gamma) \ge s + 1 \ge 1$.

Suppose first that $\gamma = 1$, or $p$ is odd, or $p = 2$ with $m \ge 2$ and $\gamma \equiv 1 \pmod 4$. By \eqref{eq:lte}, we have $v_p(S_j(\gamma)) = \min(v_p(j), m)$ for every $j \ge 1$. Since $\gamma^j - 1 = (\gamma - 1)S_j(\gamma)$, the congruence $\gamma^j \equiv 1 \pmod{p^m}$ holds if and only if $v_p(1 - \gamma) + v_p(j) \ge m$, which yields $\ord_{p^m}(\gamma) = p^{m - v_p(1 - \gamma)} \le p^{m - s - 1}$. Meanwhile, $v_p(t S_j(\gamma)) = \min(s + v_p(j), m)$, so $t S_j(\gamma) \equiv 0 \pmod{p^m}$ holds if and only if $v_p(j) \ge m - s$. Because $g^j = (t S_j(\gamma), \gamma^j)$ and $m - s > m - v_p(1 - \gamma)$, we have $g^j = (0, 1)$ if and only if $v_p(j) \ge m - s$, whence $\ord(g) = p^{m - s}$. Moreover, setting $j_1 := p^{m - s - 1}$ gives $\gamma^{j_1} \equiv 1 \pmod{p^m}$ and $v_p(t S_{j_1}(\gamma)) = m - 1$. Thus $g^{j_1} = (p^{m - 1}u, 1)$ for some unit $u \in (\Z/p^m\Z)^\times$, so $(p^{m - 1}, 1) \in \langle g^{j_1} \rangle \le \langle g \rangle$.

Suppose remaining that $p = 2$, $m \ge 2$, and $\gamma \equiv -1 \pmod 4$. Then $v_2(1 - \gamma) = 1$, which forces $s = 0$ and $v := v_2(1 + \gamma) \ge 2$. We have $g \neq (0, 1)$ and $g^2 = (t(1 + \gamma), \gamma^2)$. If $v = m$, then $\gamma = -1$, so $g^2 = (0, 1)$ and $\ord(g) = 2 = 2^{m + 1 - m}$. If $2 \le v \le m - 1$, then $1 - \gamma^2 = (1 - \gamma)(1 + \gamma)$ gives $v_2(1 - \gamma^2) = v + 1 \ge 3$, so $\gamma^2 \equiv 1 \pmod 8$, whereas $v_2(t(1 + \gamma)) = v < v + 1$. Applying the preceding case to $g^2$ yields $\ord(g^2) = 2^{m - v} \ge 2$ and $(2^{m - 1}, 1) \in \langle g^2 \rangle \le \langle g \rangle$. Consequently, $\ord(g) = 2\ord(g^2) = 2^{m + 1 - v} \ge 4$.
\end{proof}

We now show that no subgroup of $\AGL(1, \Z/p^m\Z)$ can act as the automorphism group of a chiral polytope of rank other than $3$, extending the finite-field rank restriction of \cite{AngeloneSchulte2026,Shen2026} to all prime-power residue rings.

\begin{proposition}\label{prop:rank-bound}
For every prime $p \ge 2$ and every integer $m \ge 1$, no subgroup of $\AGL(1, \Z/p^m\Z)$ is isomorphic to the full automorphism group of an abstract chiral $n$-polytope of rank $n \neq 3$.
\end{proposition}

\begin{proof}
Every abstract chiral polytope has rank $n \ge 3$. Suppose toward a contradiction that $G = \langle \sigma_1, \dots, \sigma_{n-1} \rangle \le \AGL(1, \Z/p^m\Z)$ is the automorphism group of a chiral $n$-polytope with $n \ge 4$. By \eqref{eq:wij} and Lemma~\ref{lem:no-inv-gen}, we have $\ord(\sigma_i) \ge 3$ for all $1 \le i \le n - 1$, $\langle \sigma_1 \rangle \cap \langle \sigma_2 \rangle = \{1\}$, and the three elements
\[
    w_{1,2} := \sigma_1\sigma_2, \qquad w_{2,3} := \sigma_2\sigma_3, \qquad w_{1,3} := \sigma_1\sigma_2\sigma_3
\]
all have order $2$ in $\AGL(1, \Z/p^m\Z)$.

If $p$ is odd, then $(\Z/p^m\Z)^\times \cong C_{(p-1)p^{m-1}}$ is cyclic of even order, so $-1$ is its unique involution. An element $(t, \gamma) \neq (0, 1)$ in $\AGL(1, \Z/p^m\Z)$ satisfies $(t, \gamma)^2 = (t(1 + \gamma), \gamma^2) = (0, 1)$ if and only if $\gamma = -1$. Consequently $\pi(w_{1,2}) = \pi(w_{2,3}) = \pi(w_{1,3}) = -1$, which forces $\pi(\sigma_1) = 1$ and $\pi(\sigma_2) = -1$. Thus $\sigma_2$ has the form $(t, -1)$ and is an involution, contradicting Lemma~\ref{lem:no-inv-gen}.

If $p = 2$, then every involution $w \in \AGL(1, \Z/2^m\Z)$ satisfies $\pi(w)^2 = 1$ in the abelian group $(\Z/2^m\Z)^\times$. From $\sigma_1 = w_{1,3}w_{2,3}$ and $\sigma_2 = \sigma_1^{-1}w_{1,2}$, we obtain $\pi(\sigma_1)^2 = \pi(\sigma_2)^2 = 1$, so $\sigma_1^2, \sigma_2^2 \in \ker(\pi) = T \cong C_{2^m}$. Because $\ord(\sigma_1) \ge 3$ and $\ord(\sigma_2) \ge 3$, both $\sigma_1^2$ and $\sigma_2^2$ are non-identity elements of the cyclic $2$-group $T$. Therefore both $\langle \sigma_1^2 \rangle \le \langle \sigma_1 \rangle$ and $\langle \sigma_2^2 \rangle \le \langle \sigma_2 \rangle$ contain the unique involution $(2^{m-1}, 1)$ of $T$, contradicting $\langle \sigma_1 \rangle \cap \langle \sigma_2 \rangle = \{1\}$.
\end{proof}

\section{Odd Prime Powers \texorpdfstring{$\AGL(1, \Z/p^m\Z)$}{AGL(1, Z/p\^{}m Z)}}\label{sec4:odd}

Throughout this section, let $p \ge 3$ be an odd prime and let $m \ge 1$. Since $(\Z/p^m\Z)^\times \cong C_{p-1} \times C_{p^{m-1}}$ is cyclic of order $\varphi(p^m) = (p - 1)p^{m-1}$, every subgroup $H \le (\Z/p^m\Z)^\times$ of even order is uniquely determined by its order $|H| = 2kp^r$, where $k \ge 1$ satisfies $2k \mid (p - 1)$ and $0 \le r \le m - 1$. For each $0 \le r \le m - 1$, let
\[
    P_r := \{\gamma \in (\Z/p^m\Z)^\times : \gamma \equiv 1 \pmod{p^{m-r}}\} \cong C_{p^r}
\]
denote the unique subgroup of $(\Z/p^m\Z)^\times$ of order $p^r$. Note that $-1$ is the unique involution of $(\Z/p^m\Z)^\times$. Accordingly, the involutions of $\AGL(1, \Z/p^m\Z)$ are precisely the $p^m$ elements $(t, -1)$ with $t \in \Z/p^m\Z$.

\subsection{Normal subgroups}\label{subsec4.1:odd-normal}

We first determine the automorphism group of any normal subgroup $G = (\Z/p^m\Z) \rtimes H \trianglelefteq \AGL(1, \Z/p^m\Z)$ with $|H|$ even. When $r \ge 1$, the translation subgroup $T$ is no longer a Sylow $p$-subgroup of $G$, yet it remains characteristic as the derived subgroup.

\begin{lemma}\label{lem:odd-aut}
Let $p \ge 3$ be an odd prime, let $m \ge 1$, and let $H \le (\Z/p^m\Z)^\times$ be a subgroup of even order $2kp^r$, where $2k \mid (p - 1)$ and $0 \le r \le m - 1$. Put $G = (\Z/p^m\Z) \rtimes H \trianglelefteq \AGL(1, \Z/p^m\Z)$. Then $[G, G] = T$, and conjugation in $\AGL(1, \Z/p^m\Z)$ induces an isomorphism
\begin{equation}\label{eq:odd-aut-iso}
    \iota : \AGL(1, \Z/p^m\Z) \xrightarrow{\;\sim\;} \Aut(G), \qquad \iota_{(c, \lambda)}(t, \gamma) = \big(\lambda t + c(1 - \gamma),\, \gamma\big).
\end{equation}
In particular, every $\phi \in \Aut(G)$ induces the identity map on $G/T \cong H$, so $\pi(\phi(g)) = \pi(g)$ for all $g \in G$.
\end{lemma}

\begin{proof}
Because $G/T \cong H$ is abelian, we have $[G, G] \le T$. Conversely, $|H|$ is even, so $-1 \in H$. For every $t \in \Z/p^m\Z$,
\[
    [(t, 1),\, (0, -1)] = (t, 1)(0, -1)(-t, 1)(0, -1) = (2t, 1) \in [G, G].
\]
Since $p$ is odd, $2$ is invertible in $\Z/p^m\Z$, and hence $[G, G] = T$.

Because $T \le G$ and $\AGL(1, \Z/p^m\Z)/T$ is abelian, $G$ is normal in $\AGL(1, \Z/p^m\Z)$. Equation~\eqref{eq:agl-conj} defines a homomorphism $\iota : \AGL(1, \Z/p^m\Z) \to \Aut(G)$. Fix a generator $\gamma_0$ of the cyclic group $H$. Since $\ord(\gamma_0) = 2kp^r$ is even, we have $\gamma_0 \not\equiv 1 \pmod p$ and thus $1 - \gamma_0 \in (\Z/p^m\Z)^\times$. If $(c, \lambda) \in \ker(\iota)$, evaluating $\iota_{(c, \lambda)}$ at $(1, 1)$ gives $\lambda = 1$, and evaluating at $(0, \gamma_0)$ gives $c(1 - \gamma_0) = 0$, so $c = 0$. Hence $\iota$ is injective and $|\Aut(G)| \ge |\AGL(1, \Z/p^m\Z)| = p^m \varphi(p^m)$.

For the reverse inequality, let $\phi \in \Aut(G)$. Since $T = [G, G]$ is characteristic in $G$, the restriction of $\phi$ to $T \cong \Z/p^m\Z$ has the form $\phi(t, 1) = (\lambda t, 1)$ for a unique unit $\lambda \in (\Z/p^m\Z)^\times$. Write $\phi(0, \gamma_0) = (c_0, \gamma_0')$ with $c_0 \in \Z/p^m\Z$ and $\gamma_0' \in H$. Applying $\phi$ to $(0, \gamma_0)(1, 1)(0, \gamma_0)^{-1} = (\gamma_0, 1)$ gives $(\gamma_0' \lambda, 1) = (\lambda \gamma_0, 1)$, so $\gamma_0' = \gamma_0$. Because $G = \langle (1, 1), (0, \gamma_0) \rangle$, the automorphism $\phi$ is uniquely determined by the pair $(c_0, \lambda) \in \Z/p^m\Z \times (\Z/p^m\Z)^\times$. Thus $|\Aut(G)| \le p^m \varphi(p^m)$, and $\iota$ is an isomorphism.
\end{proof}

\begin{theorem}\label{thm:odd-normal}
Let $p \ge 3$ be an odd prime and $m \ge 1$. Let $G = (\Z/p^m\Z) \rtimes H \trianglelefteq \AGL(1, \Z/p^m\Z)$ with $|H| = 2kp^r$, where $2k \mid (p - 1)$ and $0 \le r \le m - 1$. Then $G$ is the full automorphism group of a chiral polytope $\mathcal{P}$ if and only if $(k, r) \neq (1, 0)$. In that case, $\mathcal{P}$ has rank $3$ and satisfies one of the following.
\begin{enumerate}[label=\textup{(\alph*)}]
    \item If $k \ge 2$, then $\mathcal{P}$ has type $\{2kp^r, 2kp^r\}$ when $k$ is even, and $\{kp^r, 2kp^r\}$ or $\{2kp^r, kp^r\}$ when $k$ is odd. It is improperly self-dual if and only if $(k, r) = (2, 0)$ and non-self-dual in all other cases. Moreover,
    \[
        N_{\mathrm{iso}} = \begin{cases}
            \varphi(2kp^r)/2 & \text{if } k \text{ is even}, \\
            \varphi(kp^r) & \text{if } k \text{ is odd},
        \end{cases}
        \qquad
        N_{\mathrm{iso,dual}} = \begin{cases}
            1 & \text{if } (k, r) = (2, 0), \\
            N_{\mathrm{iso}}/2 & \text{otherwise}.
        \end{cases}
    \]
    \item If $k = 1$ and $r \ge 1$, then $m \ge 2$ and $\mathcal{P}$ is tight and non-self-dual, of type $\{p^m, 2p^r\}$ or $\{2p^r, p^m\}$, with $N_{\mathrm{iso}} = \varphi(p^r)$ and $N_{\mathrm{iso,dual}} = \varphi(p^r)/2$.
\end{enumerate}
\end{theorem}

\begin{proof}
By Proposition~\ref{prop:rank-bound}, any chiral polytope with automorphism group $G$ has rank $3$. If $(k, r) = (1, 0)$, then $G \cong D_{2p^m}$ is dihedral. Any generating pair $(x, y)$ of $D_{2p^m}$ with $\ord(xy) = 2$ has one generator of order $2$, violating Lemma~\ref{lem:no-inv-gen}.

Assume that $(k, r) \neq (1, 0)$, so $|H| = 2kp^r \ge 4$. Let $(x, y) = ((a, \alpha), (b, \beta))$ be a generating pair of $G$ satisfying \eqref{eq:pair-conds}. From $\ord(xy) = 2$ we deduce $\alpha\beta = -1$, so $\beta = -\alpha^{-1}$ and $H = \pi(G) = \langle \alpha, -1 \rangle$. Define
\[
    S(H) := \{\alpha \in H : \langle \alpha, -1 \rangle = H\} \subseteq H \setminus \{1, -1\}.
\]

Suppose first that $k \ge 2$. Under reduction modulo $p$, the group $H \cong C_{2kp^r}$ maps onto the unique subgroup of $(\Z/p\Z)^\times$ of order $2k \ge 4$. Hence every $\alpha \in S(H)$ satisfies $\alpha \not\equiv \pm 1 \pmod p$, so $1 - \alpha$, $1 + \alpha$, and $1 - \beta = 1 + \alpha^{-1}$ all lie in $(\Z/p^m\Z)^\times$. By Lemma~\ref{lem:fixed-point}(a), the element $y$ fixes the unique point $z_0 = b(1 - \beta)^{-1}$. Conjugating $(x, y)$ by $(-z_0, 1) \in T$ sends $y$ to $(0, \beta)$ and $x$ to $(a', \alpha)$ for some $a' \in \Z/p^m\Z$. If $p \mid a'$, then both generators would lie in the proper subgroup $(p\Z/p^m\Z) \rtimes H$ of $G$, contradicting $\langle x, y \rangle = G$. Thus $a' \in (\Z/p^m\Z)^\times$. Applying the automorphism $\iota_{(0, (a')^{-1})} \in \Aut(G)$ from Lemma~\ref{lem:odd-aut} transforms $(x, y)$ into the canonical pair
\begin{equation}\label{eq:odd-canon}
    (x_\alpha, y_\alpha) := \big((1, \alpha),\, (0, -\alpha^{-1})\big).
\end{equation}

Conversely, for any $\alpha \in S(H)$, put $K := \langle x_\alpha, y_\alpha \rangle \le G$. Then $x_\alpha y_\alpha = (1, -1) \in K$ has order $2$, and the commutator $[x_\alpha y_\alpha, y_\alpha] = (1 - \beta, 1) \in K \cap T$ generates $T$ because $1 - \beta$ is a unit. Since $\pi(K) = \langle \alpha, -1 \rangle = H$, it follows that $K = G$. By Lemma~\ref{lem:fixed-point}(a), $x_\alpha$ fixes the unit $z_1 = (1 - \alpha)^{-1}$ while $y_\alpha$ fixes $0$. An element $x_\alpha^j = ((1 - \alpha^j)z_1, \alpha^j)$ fixes $0$ if and only if $(1 - \alpha^j)z_1 \equiv 0 \pmod{p^m}$, which forces $\alpha^j = 1$ and $x_\alpha^j = (0, 1)$. Hence $\langle x_\alpha \rangle \cap \langle y_\alpha \rangle = \{1\}$. Moreover, by Lemma~\ref{lem:odd-aut}, any $\tau \in \Aut(G)$ with $\tau(x_\alpha) = x_\alpha^{-1}$ would satisfy $\alpha = \pi(\tau(x_\alpha)) = \pi(x_\alpha^{-1}) = \alpha^{-1}$, contradicting $\alpha \notin \{1, -1\}$. Thus $(x_\alpha, y_\alpha)$ defines a chiral polyhedron $\mathcal{P}_\alpha$ of type $\{\ord(\alpha), \ord(-\alpha^{-1})\}$.

If $k \ge 2$ is even, then $4 \mid 2kp^r$, so $-1$ lies in the unique subgroup of index $2$ in $H \cong C_{2kp^r}$. Consequently, $S(H) = \{\alpha \in H : \ord(\alpha) = 2kp^r\}$ has cardinality $\varphi(2kp^r)$, and every $\mathcal{P}_\alpha$ has type $\{2kp^r, 2kp^r\}$. If $k \ge 3$ is odd, then $H \cong C_2 \times C_{kp^r}$. In this case $S(H)$ consists of $\varphi(kp^r)$ elements of order $kp^r$, which give type $\{kp^r, 2kp^r\}$, together with $\varphi(kp^r)$ elements of order $2kp^r$, which give type $\{2kp^r, kp^r\}$. Hence $|S(H)| = 2\varphi(kp^r)$.

By Lemma~\ref{lem:odd-aut}, distinct parameters $\alpha \in S(H)$ belong to distinct $\Aut(G)$-orbits. Because $1 + \alpha \in (\Z/p^m\Z)^\times$, direct computation via \eqref{eq:odd-aut-iso} yields
\begin{align*}
    \iota_{(0,\, -\alpha)}(x_\alpha^{-1}, y_\alpha^{-1}) &= (x_{\alpha^{-1}}, y_{\alpha^{-1}}), \\
    \iota_{((1+\alpha)^{-1},\, (\alpha-1)(1+\alpha)^{-1})}(y_\alpha^{-1}, x_\alpha^{-1}) &= (x_{-\alpha}, y_{-\alpha}), \\
    \iota_{(\alpha(1+\alpha)^{-1},\, \alpha(\alpha-1)(1+\alpha)^{-1})}(y_\alpha, x_\alpha) &= (x_{-\alpha^{-1}}, y_{-\alpha^{-1}}).
\end{align*}
On $S(H)$, these induce the Klein four-group $\Delta = \{\id, R, D, D \circ R\}$ defined by $R(\alpha) = \alpha^{-1}$, $D(\alpha) = -\alpha$, and $(D \circ R)(\alpha) = -\alpha^{-1}$. Since $\alpha \neq \pm 1$ and $2\alpha \neq 0$, neither $R$ nor $D$ has a fixed point on $S(H)$. Thus proper self-duality never occurs and $N_{\mathrm{iso}} = |S(H)|/2$. Meanwhile, $(D \circ R)(\alpha) = \alpha$ holds if and only if $\alpha^2 = -1$, meaning $\ord(\alpha) = 4$. Such an element lies in $S(H)$ if and only if $|H| = 4$, that is, $(k, r) = (2, 0)$. In that case $D \circ R = \id$ on $S(H)$ and $N_{\mathrm{iso,dual}} = N_{\mathrm{iso}} = 1$. Otherwise $\Delta$ acts freely on $S(H)$ and $N_{\mathrm{iso,dual}} = |S(H)|/4 = N_{\mathrm{iso}}/2$. This proves~(a).

Now suppose that $k = 1$ and $1 \le r \le m - 1$, so $H = \langle -1 \rangle \times P_r \cong C_2 \times C_{p^r}$. An element $\alpha \in H$ belongs to $S(H)$ if and only if either $\alpha \in P_r$ has order $p^r$, or $-\alpha \in P_r$ has order $p^r$.

In the first subcase, $\alpha \in P_r$ has order $p^r$, so $\alpha \equiv 1 \pmod p$, $v_p(1 - \alpha) = m - r$, and $\beta = -\alpha^{-1} \equiv -1 \pmod p$ has order $2p^r$. Because $1 - \beta \equiv 2 \pmod p$ is a unit, conjugating $(x, y)$ in $\AGL(1, \Z/p^m\Z)$ as above carries $(x, y)$ to $(x_\alpha, y_\alpha) = ((1, \alpha), (0, -\alpha^{-1}))$. Since $v_p(1) = 0 < m - r = v_p(1 - \alpha)$, Lemma~\ref{lem:fixed-point}(b) gives $\ord(x_\alpha) = p^m$, while Lemma~\ref{lem:fixed-point}(a) gives $\ord(y_\alpha) = 2p^r$. An element $x_\alpha^j = (S_j(\alpha), \alpha^j)$ lies in $\langle y_\alpha \rangle$ if and only if $S_j(\alpha) \equiv 0 \pmod{p^m}$. By \eqref{eq:lte}, this holds if and only if $p^m \mid j$, so $x_\alpha^j = (0, 1)$ and $\langle x_\alpha \rangle \cap \langle y_\alpha \rangle = \{1\}$. Since $[x_\alpha y_\alpha, y_\alpha] = (1 - \beta, 1)$ generates $T$ and $\pi(\langle x_\alpha, y_\alpha \rangle) = H$, we obtain $\langle x_\alpha, y_\alpha \rangle = G$. Moreover, $|G| = 2p^{m+r} = \ord(x_\alpha)\ord(y_\alpha)$, so $\mathcal{P}_\alpha$ is tight of type $\{p^m, 2p^r\}$.

In the second subcase, $-\alpha \in P_r$ has order $p^r$, so $\ord(\alpha) = 2p^r$ and $1 - \alpha$ is a unit. Conjugating $(x, y)$ by $(-a(1 - \alpha)^{-1}, 1)$ sends $x$ to $(0, \alpha)$ and $y$ to $(b', -\alpha^{-1})$ for some unit $b' \in (\Z/p^m\Z)^\times$. Scaling further by $(0, (b'\alpha)^{-1})$ sends $(x, y)$ to $((0, \alpha), (\alpha^{-1}, -\alpha^{-1}))$. Setting $\alpha' := -\alpha \in P_r$, this is precisely the proper-dual pair $(y_{\alpha'}^{-1}, x_{\alpha'}^{-1})$ of $(x_{\alpha'}, y_{\alpha'})$, which defines the dual polyhedron of type $\{2p^r, p^m\}$.

Chirality in both subcases follows from Lemma~\ref{lem:odd-aut} since $\alpha \neq \alpha^{-1}$, and non-self-duality is immediate from $p^m \neq 2p^r$. Distinct generators $\alpha \in P_r$ lie in distinct $\Aut(G)$-orbits by Lemma~\ref{lem:odd-aut}, and $\iota_{(0, -\alpha)}(x_\alpha^{-1}, y_\alpha^{-1}) = (x_{\alpha^{-1}}, y_{\alpha^{-1}})$ pairs $\alpha$ with $\alpha^{-1}$. Hence the $\varphi(p^r)$ generators of $P_r$ yield $\varphi(p^r)/2$ isomorphism classes of type $\{p^m, 2p^r\}$ and $\varphi(p^r)/2$ dual classes of type $\{2p^r, p^m\}$. Therefore $N_{\mathrm{iso}} = \varphi(p^r)$ and $N_{\mathrm{iso,dual}} = \varphi(p^r)/2$.
\end{proof}

Specializing Theorem~\ref{thm:odd-normal} to $2k = p - 1$ and $r = m - 1$ characterizes the full group $\AGL(1, \Z/p^m\Z)$ for all odd prime powers.

\begin{corollary}\label{cor:odd-full}
Let $p \ge 3$ be an odd prime and let $m \ge 1$. Then $\AGL(1, \Z/p^m\Z)$ is the full automorphism group of an abstract chiral polyhedron if and only if $p^m \ge 5$. 
\end{corollary}

\subsection{Arbitrary subgroups and non-centerless realizations}\label{subsec4.2:odd-all}

We next extend the classification to arbitrary subgroups of $\AGL(1, \Z/p^m\Z)$. For $0 \le s \le m - 1$, $2k \mid (p - 1)$, and $0 \le r \le m - 1$, define
\[
    G_{s, k, r} := (p^s\Z/p^m\Z) \rtimes H_{k, r} \cong C_{p^{m-s}} \rtimes C_{2kp^r},
\]
where $H_{k,r}$ is the unique subgroup of $(\Z/p^m\Z)^\times$ of order $2kp^r$.

\begin{lemma}\label{lem:odd-sub-red}
Let $p \ge 3$ be an odd prime and let $m \ge 1$. Suppose that $G \le \AGL(1, \Z/p^m\Z)$ is generated by a chiral generating pair $(x, y)$. Then, up to duality and conjugacy in $\AGL(1, \Z/p^m\Z)$, the group $G$ equals $G_{s,k,r}$ and $(x, y)$ equals the canonical pair
\begin{equation}\label{eq:odd-sub-canon}
    (x_{s, \alpha}, y_\alpha) := \big((p^s, \alpha),\, (0, -\alpha^{-1})\big)
\end{equation}
for some $\alpha \in H_{k,r}$ with $\langle \alpha, -1 \rangle = H_{k,r}$ and $1 + \alpha^{-1} \in (\Z/p^m\Z)^\times$. Moreover, the parameters satisfy one of the following:
\begin{enumerate}[label=\textup{(\alph*)}]
    \item $k \ge 2$, and either $s = 0$ or $r = 0$;
    \item $k = 1$ and $0 \le s < r \le m - s$, in which case $\ord(x_{s,\alpha}) = p^{m-s}$, $\ord(y_\alpha) = 2p^r$, and $Z(G_{s,1,r}) = \{0\} \times P_s \cong C_{p^s}$.
\end{enumerate}
\end{lemma}

\begin{proof}
Since $G = \langle x, y \rangle$ is non-abelian, $G$ is neither contained in $T$ nor disjoint from $T \setminus \{(0, 1)\}$. Thus $G \cap T = p^s\Z/p^m\Z \times \{1\} \cong C_{p^{m-s}}$ for a unique integer $0 \le s \le m - 1$. Because $G$ contains the involution $xy$, its projection $\pi(G)$ contains $-1$, so $\pi(G) = H_{k,r}$ has even order $2kp^r$. If $|\pi(G)| = 2$, then $G \cong D_{2p^{m-s}}$ is dihedral and admits no generating pair with $\ord(x), \ord(y) \ge 3$ and $\ord(xy) = 2$. Hence $2kp^r \ge 4$. Write $x = (a, \alpha)$ and $y = (b, \beta)$, so $\beta = -\alpha^{-1}$ and $\langle \alpha, -1 \rangle = H_{k,r}$.

As in the proof of Theorem~\ref{thm:odd-normal}, at least one of $1 - \alpha$ and $1 - \beta$ is a unit in $(\Z/p^m\Z)^\times$. Passing to the proper-dual pair $(y^{-1}, x^{-1})$ if necessary, we may assume that $1 - \beta = 1 + \alpha^{-1}$ is a unit. Conjugating $G$ by $(-b(1 - \beta)^{-1}, 1) \in T$ moves $y$ to $(0, \beta)$ and $x$ to $(a', \alpha)$. Since $[xy, y] = (a'(1 - \beta), 1) \in G \cap T$ and $\langle (a', \alpha), (0, \beta) \rangle \le (a'\Z/p^m\Z) \rtimes H_{k,r}$, we must have $v_p(a') = s$. Writing $a' = p^s u$ with $u \in (\Z/p^m\Z)^\times$ and conjugating by $(0, u^{-1})$ maps $(x, y)$ to $(x_{s, \alpha}, y_\alpha)$ and $G$ to $G_{s, k, r}$. Notice that if $(x, y)$ already generates the fixed subgroup $G_{s, k, r}$, then $b \in p^s\Z/p^m\Z$, so both conjugations restrict to automorphisms in $\Aut(G_{s, k, r})$.

Suppose first that $k \ge 2$. Then $1 - \alpha$ is also a unit, so $x_{s, \alpha}$ fixes $z_0 = p^s(1 - \alpha)^{-1}$ with $v_p(z_0) = s$. If $s \ge 1$ and $r \ge 1$, then $j := 2kp^{r-1}$ satisfies $\alpha^j \in P_1 \setminus \{1\}$. Hence $p^{m-1} \mid (1 - \alpha^j)$ and $p^m \mid (1 - \alpha^j)z_0$. Thus $x_{s,\alpha}^j = (0, \alpha^j)$ is a non-identity element of $\{0\} \times P_1 \le \langle y_\alpha \rangle$, contradicting $\langle x_{s,\alpha} \rangle \cap \langle y_\alpha \rangle = \{1\}$. Therefore either $s = 0$ or $r = 0$, giving~(a).

Suppose now that $k = 1$ and $r \ge 1$. Then $\alpha \in P_r$ has order $p^r$ and $v_p(1 - \alpha) = m - r$. We test the intersection condition $\langle x_{s,\alpha} \rangle \cap \langle y_\alpha \rangle = \{1\}$ in three cases. If $s < m - r$, then $v_p(p^s) < v_p(1 - \alpha)$, so Lemma~\ref{lem:fixed-point}(b) gives $\ord(x_{s,\alpha}) = p^{m-s}$. Moreover, $x_{s,\alpha}^j$ fixes $0$ if and only if $p^m \mid p^s S_j(\alpha)$, which by \eqref{eq:lte} means $p^{m-s} \mid j$, so $\langle x_{s,\alpha} \rangle \cap \langle y_\alpha \rangle = \{1\}$. If $s = m - r$, then there is a unit $z_0 \in (\Z/p^m\Z)^\times$ with $(1 - \alpha)z_0 = p^s$, so $x_{s,\alpha}$ fixes $z_0$ and has order $\ord_{p^m}(\alpha) = p^r = p^{m-s}$. Since $z_0$ is invertible, $p^m \mid (1 - \alpha^j)z_0$ forces $\alpha^j = 1$, so $\langle x_{s,\alpha} \rangle \cap \langle y_\alpha \rangle = \{1\}$ still holds. If $s > m - r$, then $(1 - \alpha)z_0 = p^s$ has a solution $z_0 \in \Z/p^m\Z$ with $v_p(z_0) = s - m + r \ge 1$. Taking $j = p^{m-s} < p^r$ gives $v_p(1 - \alpha^j) = 2m - r - s$ and $v_p((1 - \alpha^j)z_0) = m$, yielding a nontrivial element $x_{s,\alpha}^{p^{m-s}} = (0, \alpha^{p^{m-s}}) \in \langle x_{s,\alpha} \rangle \cap \langle y_\alpha \rangle$. Hence \eqref{eq:pair-conds} holds if and only if $1 \le r \le m - s$, with $\ord(x_{s,\alpha}) = p^{m-s}$ and $\ord(y_\alpha) = 2p^r$.

Finally, because $(0, -1)$ inverts $p^s\Z/p^m\Z$, the center $Z(G_{s,1,r})$ lies in $\{0\} \times H_{1,r}$. An element $(0, \gamma) \in \{0\} \times H_{1,r}$ centralizes $(p^s, 1)$ if and only if $\gamma \equiv 1 \pmod{p^{m-s}}$, that is, $\gamma \in P_s$. Thus $Z(G_{s,1,r}) = \{0\} \times P_{\min(r,s)} \cong C_{p^{\min(r,s)}}$. If $r \le s$, then $P_r$ centralizes $p^s\Z/p^m\Z$ and $G_{s,1,r} \cong D_{2p^{m-s}} \times C_{p^r}$. Combining the reflection automorphism of $D_{2p^{m-s}}$ with inversion on $C_{p^r}$ inverts both $x_{s,\alpha}$ and $y_\alpha$, making the polyhedron directly regular. Therefore chirality requires $0 \le s < r \le m - s$, which proves~(b).
\end{proof}

\begin{theorem}\label{thm:odd-all}
Let $p \ge 3$ be an odd prime and let $m \ge 1$. Every chiral subgroup $G \le \AGL(1, \Z/p^m\Z)$ is conjugate in $\AGL(1, \Z/p^m\Z)$ to some $G_{s,k,r}$, and belongs to precisely one of the following two classes.
\begin{enumerate}[label=\textup{(\alph*)}]
    \item \emph{Faithful reductions to normal subgroups:} Either $s = 0$ with $(k, r) \neq (1, 0)$, or $k \ge 2$ with $r = 0$ and $1 \le s \le m - 1$. In both cases $G_{s,k,r}$ is isomorphic to a normal subgroup of $\AGL(1, \Z/p^{m-s}\Z)$ classified in Theorem~\ref{thm:odd-normal}.
    \item \emph{Non-centerless $p$-adic family:} $k = 1$, $m \ge 3$, and $1 \le s < r \le m - s$. Here $G_{s,1,r} \cong C_{p^{m-s}} \rtimes C_{2p^r}$ has order $2p^{m-s+r}$ and nontrivial center $Z(G_{s,1,r}) \cong C_{p^s}$. Distinct triples $(m, s, r)$ in this range yield pairwise non-isomorphic groups, none of which is isomorphic to a normal subgroup of $\AGL(1, \Z/p^{m'}\Z)$ for any $m' \ge 1$. Every chiral polyhedron $\mathcal{P}$ with $\Gamma(\mathcal{P}) \cong G_{s,1,r}$ is tight and non-self-dual, of type $\{p^{m-s}, 2p^r\}$ or $\{2p^r, p^{m-s}\}$, with
    \[
        N_{\mathrm{iso}} = \varphi(p^{r-s}), \qquad N_{\mathrm{iso,dual}} = \frac{\varphi(p^{r-s})}{2}.
    \]
\end{enumerate}
\end{theorem}

\begin{proof}
By Lemma~\ref{lem:odd-sub-red}, every chiral subgroup is conjugate to some $G_{s,k,r}$ in~(a) or~(b). When $k \ge 2$ and $r = 0$, we have $\gcd(|H_{k,0}|, p) = \gcd(2k, p) = 1$, so reduction modulo $p^{m-s}$ maps $H_{k,0}$ faithfully onto the unique subgroup of $(\Z/p^{m-s}\Z)^\times$ of order $2k$. Hence $G_{s,k,0} \cong (\Z/p^{m-s}\Z) \rtimes C_{2k} \trianglelefteq \AGL(1, \Z/p^{m-s}\Z)$, completing~(a).

Assume now that $k = 1$, $m \ge 3$, and $1 \le s < r \le m - s$, and write $G = G_{s,1,r}$. By Lemma~\ref{lem:odd-sub-red}(b), each canonical pair $(x_{s,\alpha}, y_\alpha)$ satisfies \eqref{eq:pair-conds} with $\ord(x_{s,\alpha}) = p^{m-s}$, $\ord(y_\alpha) = 2p^r$, and $|G| = 2p^{m-s+r} = \ord(x_{s,\alpha})\ord(y_\alpha)$, so the resulting polyhedron is tight. Its derived subgroup $[G, G] = p^s\Z/p^m\Z \cong C_{p^{m-s}}$ is characteristic, and conjugation by $x_{s,\alpha}$ acts on $[G, G]$ as multiplication by $\alpha \pmod{p^{m-s}}$, which has order $p^{r-s} \ge p \ge 3$. Any $\tau \in \Aut(G)$ with $\tau(x_{s,\alpha}) = x_{s,\alpha}^{-1}$ would force $\alpha \equiv \alpha^{-1} \pmod{p^{m-s}}$, a contradiction. Thus $\mathcal{P}(G; x_{s,\alpha}, y_\alpha)$ is chiral, and it is non-self-dual because $p^{m-s} \neq 2p^r$. The invariants $|[G, G]| = p^{m-s}$, $|G/[G, G]| = 2p^r$, and $|Z(G)| = p^s$ uniquely recover $(m, s, r)$, while Lemma~\ref{lem:odd-aut} shows that all groups in~(a) are centerless.

To count isomorphism and duality classes, let $u_0 := (p^s, 1)$ generate $[G, G] \cong C_{p^{m-s}}$. Then $G = \langle u_0 \rangle \rtimes \langle y_\alpha \rangle$ with $y_\alpha u_0 y_\alpha^{-1} = u_0^{-\alpha^{-1}}$. Since $\alpha^{p^r} = 1$ and $p^r + 1$ is even, we have $y_\alpha^{-(p^r+1)} = (0, \alpha)$ and hence $x_{s,\alpha} = u_0 y_\alpha^{-(p^r+1)}$. If $\alpha, \alpha' \in P_r$ of order $p^r$ satisfy $\alpha \equiv \alpha' \pmod{p^{m-s}}$, then $-\alpha^{-1} \equiv -(\alpha')^{-1} \pmod{p^{m-s}}$, so the map $u_0 \mapsto u_0$, $y_\alpha \mapsto y_{\alpha'}$ defines an automorphism in $\Aut(G)$ sending $(x_{s,\alpha}, y_\alpha)$ to $(x_{s,\alpha'}, y_{\alpha'})$. Conversely, any $\phi \in \Aut(G)$ sending $(x_{s,\alpha}, y_\alpha)$ to $(x_{s,\alpha'}, y_{\alpha'})$ preserves $[G, G]$ and forces $\alpha \equiv \alpha' \pmod{p^{m-s}}$.

As $\alpha = 1 + u p^{m-r}$ with $p \nmid u$ ranges over generators of $P_r$, its residue modulo $p^{m-s}$ takes precisely $\varphi(p^{r-s})$ values. Conjugation by $(0, -\alpha)$ normalizes $G$ and maps $(x_{s,\alpha}^{-1}, y_\alpha^{-1})$ to $(x_{s,\alpha^{-1}}, y_{\alpha^{-1}})$, which pairs $\alpha$ with $\alpha^{-1}$ modulo $p^{m-s}$. Thus we obtain $\varphi(p^{r-s})/2$ isomorphism classes of type $\{p^{m-s}, 2p^r\}$ and $\varphi(p^{r-s})/2$ dual classes of type $\{2p^r, p^{m-s}\}$, yielding $N_{\mathrm{iso}} = \varphi(p^{r-s})$ and $N_{\mathrm{iso,dual}} = \varphi(p^{r-s})/2$.
\end{proof}

\begin{remark}\label{rem:order162}
The smallest non-centerless group in Theorem~\ref{thm:odd-all}(b) occurs at $(p,m,s,r) = (3,3,1,2)$, where $G_{1,1,2} = (3\Z/27\Z) \rtimes C_{18} \cong C_9 \rtimes C_{18}$ has order $162$ and center of order $3$. It realizes tight chiral polyhedra of types $\{9,18\}$ and $\{18,9\}$ and genus $28$. Together with $G_{0,1,1} \cong C_{27} \rtimes C_6$ of types $\{27,6\}$ and $\{6,27\}$ and genus $25$, this accounts for both chiral polyhedron groups of order $162$ in Conder's census~\cite{ConderCensus}, and both arise as subgroups of $\AGL(1,\Z/27\Z)$. Note also that the groups $G_{s,1,r}$ in Theorems~\ref{thm:odd-normal}(b) and~\ref{thm:odd-all}(b) have metacyclic Sylow $p$-subgroups $C_{p^{m-s}} \rtimes C_{p^r}$, consistent with the characterization of tight chiral polyhedra of order $2p^M$ in~\cite{KFHLQ2025}.
\end{remark}

\section{The Dyadic Affine Group \texorpdfstring{$\AGL(1, \Z/2^m\Z)$}{AGL(1, Z/2\^{}m Z)}}\label{sec5:two}

We now turn to $p = 2$, where $\AGL(1, \Z/2^m\Z)$ is a $2$-group of order $2^{2m-1}$ and $(\Z/2^m\Z)^\times \cong C_2 \times C_{2^{m-2}}$ is non-cyclic for every $m \ge 3$.

\begin{proposition}\label{prop:two-full}
For every integer $m \ge 1$, the full group $\AGL(1, \Z/2^m\Z)$ is never isomorphic to the automorphism group of an abstract chiral polytope.
\end{proposition}

\begin{proof}
By Proposition~\ref{prop:rank-bound}, any chiral polytope with automorphism group $\AGL(1, \Z/2^m\Z)$ has rank $3$, so the group must be $2$-generated. For $m = 1$, $\AGL(1, \Z/2\Z) \cong C_2$ is abelian, which violates Lemma~\ref{lem:no-inv-gen}. For $m = 2$, $\AGL(1, \Z/4\Z) \cong D_8$ has a unique cyclic subgroup of order $4$ and therefore admits no generating pair $(x, y)$ with $\ord(x), \ord(y) \ge 3$.

For $m \ge 3$, write $U := (\Z/2^m\Z)^\times \cong C_2 \times C_{2^{m-2}}$ and consider the map
\[
    \AGL(1, \Z/2^m\Z) \longrightarrow C_2 \times (U/U^2), \qquad (t, \gamma) \longmapsto (t \bmod 2,\, \gamma U^2).
\]
Because every $\gamma_1 \in U$ is odd, we have $t_1 + \gamma_1 t_2 \equiv t_1 + t_2 \pmod 2$. Hence this map is a surjective group homomorphism onto $C_2 \times C_2^2 \cong C_2^3$. Since $C_2^3$ cannot be generated by two elements, neither can $\AGL(1, \Z/2^m\Z)$.
\end{proof}

By contrast, proper subgroups of $\AGL(1, \Z/2^m\Z)$ produce two infinite families of tight chiral $2$-group polyhedra beginning at $m = 5$. For $m \ge 3$ and $2 \le v \le m - 2$, let $U_v := \{\gamma \in (\Z/2^m\Z)^\times : \gamma \equiv 1 \pmod{2^v}\} \cong C_{2^{m-v}}$.

\begin{theorem}\label{thm:two-all}
Let $m \ge 1$. Then $\AGL(1, \Z/2^m\Z)$ contains a chiral subgroup if and only if $m \ge 5$. Every chiral polytope arising from a subgroup of $\AGL(1, \Z/2^m\Z)$ has rank $3$, is tight, and is non-self-dual. Up to conjugacy in $\AGL(1, \Z/2^m\Z)$, the chiral subgroups form two disjoint families of pairwise non-isomorphic groups:
\begin{enumerate}[label=\textup{(\alph*)}]
    \item \emph{Family~I:} $G_{m,s,v}^{\mathrm{I}} := \langle (2^s, \alpha), (0, -\alpha^{-1}) \rangle$ with $\alpha \equiv 1 \pmod 4$, $v := v_2(\alpha - 1) \ge 2$, $0 \le s \le v$, and $s + v \le m - 3$. This group depends only on $(m, s, v)$, has order $2^{2m-s-v}$ and derived subgroup $C_{2^{m-s-1}}$, and realizes types $\{2^{m-s}, 2^{m-v}\}$ and $\{2^{m-v}, 2^{m-s}\}$ with $N_{\mathrm{iso}} = 2^{m-s-v-2}$ and $N_{\mathrm{iso,dual}} = 2^{m-s-v-3}$.
    \item \emph{Family~II:} $G_{m,v}^{\mathrm{II}} := \langle (1, \alpha), (0, -\alpha^{-1}) \rangle$ with $\alpha \equiv -1 \pmod 4$, $v := v_2(\alpha + 1) \ge 2$, and $2v \le m - 2$. This group depends only on $(m, v)$, has order $2^{2m-2v+1}$ and derived subgroup $C_{2^{m-v}}$, and realizes types $\{2^{m-v+1}, 2^{m-v}\}$ and $\{2^{m-v}, 2^{m-v+1}\}$ with $N_{\mathrm{iso}} = 2^{m-2v-1}$ and $N_{\mathrm{iso,dual}} = 2^{m-2v-2}$.
\end{enumerate}
\end{theorem}

\begin{proof}
By Propositions~\ref{prop:rank-bound} and~\ref{prop:two-full}, any chiral polytope arising from a subgroup of $\AGL(1, \Z/2^m\Z)$ has rank $3$ and requires $m \ge 3$. Let $(x, y)$ be a chiral generating pair in $\AGL(1, \Z/2^m\Z)$, so that $\ord(x), \ord(y) \ge 3$, $\ord(xy) = 2$, and $\langle x \rangle \cap \langle y \rangle = \{1\}$.

\medskip
\noindent\emph{Step 1: Canonical reduction.}
If neither $x$ nor $y$ fixed a point of $\Z/2^m\Z$, then Lemma~\ref{lem:fixed-point}(b) would imply $(2^{m-1}, 1) \in \langle x \rangle \cap \langle y \rangle$, contradicting \eqref{eq:pair-conds}. Thus at least one generator fixes a point. Passing to the proper-dual pair $(y^{-1}, x^{-1})$ if necessary, we may assume that $y$ fixes a point. By Lemma~\ref{lem:fixed-point}(a), conjugating by a translation sends $y$ to $(0, \beta)$ and $x$ to $(c, \alpha)$, with $\tau := xy = (c, \varepsilon)$ of order $2$. Here $\varepsilon := \alpha\beta$ lies in $\Omega_1((\Z/2^m\Z)^\times) = \{1, 2^{m-1} + 1, 2^{m-1} - 1, -1\}$ and satisfies $c(1 + \varepsilon) \equiv 0 \pmod{2^m}$. Since $G := \langle x, y \rangle$ is non-abelian, we have $c \neq 0$. Write $c = 2^s u$ with $0 \le s \le m - 1$ and $u$ odd. Conjugating by $(0, u^{-1})$ normalizes the pair to $x = (2^s, \alpha)$, $y = (0, \varepsilon\alpha^{-1})$, and $\tau = (2^s, \varepsilon)$.

If $s = m - 1$, then $(2^{m-1}, 1)$ is central in $\AGL(1, \Z/2^m\Z)$, so $x = (2^{m-1}, 1)(0, \alpha)$ and $y = (0, \varepsilon\alpha^{-1})$ commute and $G$ is abelian, a contradiction. Hence $0 \le s \le m - 2$. If $\varepsilon \in \{1, 2^{m-1} + 1\}$, then $v_2(1 + \varepsilon) = 1$, so $2^s(1 + \varepsilon) \equiv 0 \pmod{2^m}$ would force $s = m - 1$, which is impossible. Thus $\varepsilon \in \{-1, 2^{m-1} - 1\}$. When $\varepsilon = 2^{m-1} - 1$, we have $v_2(1 + \varepsilon) = m - 1$, which forces $1 \le s \le m - 2$. Moreover, $\alpha$ cannot lie in $\Omega_1((\Z/2^m\Z)^\times)$, because otherwise $\beta = \varepsilon\alpha^{-1} \in \Omega_1((\Z/2^m\Z)^\times)$ would give $\ord(y) \le 2$. Since $m \ge 3$, we have $((2^{m-1} - 1)\alpha^{-1})^2 \equiv (-\alpha^{-1})^2 \pmod{2^m}$, so $\ord_{2^m}((2^{m-1} - 1)\alpha^{-1}) = \ord_{2^m}(-\alpha^{-1}) \ge 4$. We analyze $\varepsilon = -1$, where $\beta = -\alpha^{-1}$, first and verify along the way that $\varepsilon = 2^{m-1} - 1$ produces the same subgroups and $\Aut(G)$-orbits.

\medskip
\noindent\emph{Step 2: Family~I.}
Suppose $\alpha \equiv 1 \pmod 4$. Put $v := v_2(\alpha - 1)$. Since $\alpha \notin \{1, 1 + 2^{m-1}\}$, we have $2 \le v \le m - 2$, and $\beta = -\alpha^{-1} \equiv -1 \pmod 4$ satisfies $v_2(1 + \beta) = v$ and $\ord(y_\alpha) = 2^{m-v}$. The commutator
\[
    w := [x_{s,\alpha}, y_\alpha] = (2^s, -1)(\beta 2^s, -1) = \big(2^s(1 - \beta),\, 1\big) \in T \cap G
\]
has $v_2(2^s(1 - \beta)) = s + 1$ since $1 - \beta \equiv 2 \pmod 4$. Conversely, every conjugate $y_\alpha^j \tau y_\alpha^{-j} \tau = (2^s(\beta^j - 1), 1)$ has translation valuation at least $s + 1$, while $\pi(G) = \langle \alpha, -1 \rangle = \langle -1 \rangle \times U_v$ is abelian of order $2^{m - v + 1}$. Therefore
\[
    W := [G, G] = T \cap G = \langle w \rangle = 2^{s+1}\Z/2^m\Z \cong C_{2^{m-s-1}}, \qquad |G| = 2^{m-s-1} \cdot 2^{m-v+1} = 2^{2m-s-v}.
\]
Because $\langle y_\alpha \rangle \le \{0\} \times (\langle -1 \rangle \times U_v)$ is the unique cyclic subgroup of order $2^{m-v}$ not contained in $\{0\} \times U_v$, and $\tau = (2^s, -1)$ is independent of $\alpha$, the subgroup $G = G_{m,s,v}^{\mathrm{I}} = (W \rtimes \langle y_\alpha \rangle) \rtimes \langle \tau \rangle$ depends only on $(m, s, v)$.

We test the intersection condition $\langle x_{s,\alpha} \rangle \cap \langle y_\alpha \rangle = \{1\}$ in three cases:
\begin{itemize}[leftmargin=2em]
    \item If $s < v$, then Lemma~\ref{lem:fixed-point}(b) gives $\ord(x_{s,\alpha}) = 2^{m-s}$. Moreover, $x_{s,\alpha}^j$ fixes $0$ if and only if $2^m \mid 2^s S_j(\alpha)$, which by \eqref{eq:lte} means $2^{m-s} \mid j$, so $\langle x_{s,\alpha} \rangle \cap \langle y_\alpha \rangle = \{1\}$.
    \item If $s = v$, then there is an odd unit $z_0 \in (\Z/2^m\Z)^\times$ with $(1 - \alpha)z_0 = 2^v$, so $x_{s,\alpha}$ fixes $z_0$ and has order $\ord_{2^m}(\alpha) = 2^{m-v} = 2^{m-s}$. Since $z_0$ is invertible, $2^m \mid (1 - \alpha^j)z_0$ forces $x_{s,\alpha}^j = (0, 1)$, so $\langle x_{s,\alpha} \rangle \cap \langle y_\alpha \rangle = \{1\}$.
    \item If $s > v$, then $(1 - \alpha)z_0 = 2^s$ has an even solution $z_0 \in \Z/2^m\Z$ with $v_2(z_0) = s - v \ge 1$. Hence $x_{s,\alpha}^{2^{m-v-1}} = (0, 1 + 2^{m-1})$ is a nontrivial element of $\langle x_{s,\alpha} \rangle \cap \langle y_\alpha \rangle$.
\end{itemize}
Thus \eqref{eq:pair-conds} holds if and only if $0 \le s \le v$. In that range $\ord(x_{s,\alpha}) = 2^{m-s}$, $\ord(y_\alpha) = 2^{m-v}$, and $|G| = \ord(x_{s,\alpha})\ord(y_\alpha)$, so the polyhedron is tight.

Let $u_1 := (2^{s+1}, 1)$ generate $W \cong C_{2^{m-s-1}}$. In $G = (W \rtimes \langle y_\alpha \rangle) \rtimes \langle \tau \rangle$, the defining conjugation relations are
\begin{equation}\label{eq:fam1-rels}
    y_\alpha u_1 y_\alpha^{-1} = u_1^{-\alpha^{-1}}, \qquad \tau u_1 \tau^{-1} = u_1^{-1}, \qquad \tau y_\alpha \tau^{-1} = u_1^{(1 + \alpha^{-1})/2} y_\alpha.
\end{equation}
Notice that $(1 + \alpha^{-1})/2$ is odd because $\alpha^{-1} \equiv 1 \pmod 4$. Hence, if $\alpha, \alpha' \in U_v \setminus U_{v+1}$ satisfy $\alpha \equiv \alpha' \pmod{2^{m-s-1}}$, then there is a unique unit $\lambda \in (\Z/2^{m-s-1}\Z)^\times$ such that $\lambda \frac{1 + \alpha^{-1}}{2} \equiv \frac{1 + (\alpha')^{-1}}{2} \pmod{2^{m-s-1}}$. The assignment $\phi(u_1) = u_1^\lambda$, $\phi(y_\alpha) = y_{\alpha'}$, $\phi(\tau) = \tau$ then defines an automorphism $\phi \in \Aut(G)$ mapping $(x_{s,\alpha}, y_\alpha)$ to $(x_{s,\alpha'}, y_{\alpha'})$, because $x_{s,\alpha} = \tau y_\alpha^{-1}$. Conversely, because $W = [G, G]$ is characteristic and $x_{s,\alpha} u_1 x_{s,\alpha}^{-1} = u_1^\alpha$, any $\phi \in \Aut(G)$ sending $x_{s,\alpha}$ to $x_{s,\alpha'}$ forces $\alpha \equiv \alpha' \pmod{2^{m-s-1}}$. In particular, conjugation by $(0, -\alpha)$ normalizes $G$ and maps $(x_{s,\alpha}^{-1}, y_\alpha^{-1})$ to $(x_{s,\alpha^{-1}}, y_{\alpha^{-1}})$. Therefore an automorphism inverting $(x_{s,\alpha}, y_\alpha)$ exists if and only if $\alpha \equiv \alpha^{-1} \pmod{2^{m-s-1}}$, which is equivalent to $v_2(\alpha^2 - 1) = v + 1 \ge m - s - 1$, or $s + v \ge m - 2$. Chirality therefore holds if and only if $s + v \le m - 3$. Together with $0 \le s \le v$ and $v \ge 2$, this forces $m \ge 5$.

When $1 \le s \le v$ and $s + v \le m - 3$, we have $v \le m - 4$. Then $x_{s,\alpha}^{2^{m-v-1}} = (t_0, 1 + 2^{m-1})$ has $v_2(t_0) = s + m - v - 1 \ge s + 3 > s + 1$, so $(t_0, 1) \in W$ and $z := (0, 1 + 2^{m-1}) \in G$. Because $s \ge 1$, every $(t, \gamma) \in G$ satisfies $2 \mid t$, so $z \in Z(G)$. Since $\pi$ induces an isomorphism $G/[G, G] \cong \langle -1 \rangle \times U_v$ and $z \in \langle x_{s,\alpha}, W \rangle$, there is a unique homomorphism $\eta : G \to \langle z \rangle \le Z(G)$ with $\eta(x_{s,\alpha}) = (0, 1)$ and $\eta(\tau) = z$. Then $\eta(z) = (0, 1)$ and $\eta(y_\alpha) = z$, so $\psi(g) := g\,\eta(g)$ belongs to $\Aut(G)$ and maps $(x_{s,\alpha}, y_\alpha)$ to $((2^s, \alpha), (0, (2^{m-1} - 1)\alpha^{-1}))$. This confirms that $\varepsilon = 2^{m-1} - 1$ yields the same subgroup and $\Aut(G)$-orbit.

\medskip
\noindent\emph{Step 3: Family~II.}
Suppose next that $\alpha \equiv -1 \pmod 4$. Put $v := v_2(\alpha + 1)$, so $2 \le v \le m - 2$ since $\alpha \notin \{-1, 2^{m-1} - 1\}$. Then $\beta = -\alpha^{-1} \equiv 1 \pmod 4$ satisfies $v_2(1 - \beta) = v$ and $\ord(y_\alpha) = 2^{m-v}$. Here $w = [x_{s,\alpha}, y_\alpha] = (2^s(1 - \beta), 1)$ has valuation $s + v$, while every conjugate $y_\alpha^j \tau y_\alpha^{-j} \tau = (2^s(\beta^j - 1), 1)$ has valuation at least $s + v$. Since $G$ is non-abelian, we have $s + v \le m - 1$ and $W := [G, G] = T \cap G = 2^{s+v}\Z/2^m\Z \cong C_{2^{m-s-v}}$. We test the intersection condition using $v_2(1 - \alpha) = 1$:
\begin{itemize}[leftmargin=2em]
    \item For $s = 0$, we have $v_2(1) = 0 < 1 = v_2(1 - \alpha)$. By Lemma~\ref{lem:fixed-point}(b), $\ord(x_{0,\alpha}) = 2^{m-v+1}$ and $\langle x_{0,\alpha} \rangle \cap \langle y_\alpha \rangle = \{1\}$, with $|G| = 2^{m-v} \cdot 2^{m-v+1} = 2^{2m-2v+1} = \ord(x_{0,\alpha})\ord(y_\alpha)$. Thus the polyhedron is tight. Moreover, $\langle y_\alpha \rangle = \{0\} \times U_v$ and $\tau = (1, -1)$ depend only on $(m, v)$, so $G = G_{m,v}^{\mathrm{II}} = (W \rtimes \langle y_\alpha \rangle) \rtimes \langle \tau \rangle$.
    \item For $s = 1$, there is an odd unit $z_0 \in (\Z/2^m\Z)^\times$ with $(1 - \alpha)z_0 = 2$, so $x_{1,\alpha}$ fixes $z_0$ and has order $2^{m-v}$. Conjugating $(x_{1,\alpha}, (0, \varepsilon\alpha^{-1}))$ by $(-z_0, 1) \in T$ maps $x_{1,\alpha}$ to $(0, \alpha)$ and $y$ to $(-z_0(1 - \varepsilon\alpha^{-1}), \varepsilon\alpha^{-1})$. For both $\varepsilon = -1$ and $\varepsilon = 2^{m-1} - 1$, this translation part has valuation $v$ since $v \le m - 2$. Passing to the proper-dual pair therefore reduces $s = 1$ directly to the equivelar case $s = v$ of Family~I.
    \item For $s \ge 2$, the congruence $(1 - \alpha)z_0 = 2^s$ has an even solution $z_0 \in \Z/2^m\Z$, so $x_{s,\alpha}^{2^{m-v-1}} = (0, 1 + 2^{m-1}) \in \langle x_{s,\alpha} \rangle \cap \langle y_\alpha \rangle$ is nontrivial, violating \eqref{eq:pair-conds}.
\end{itemize}
Thus, up to duality, only $s = 0$ is new, and $s = 0$ forces $\varepsilon = -1$. Let $u_v := (2^v, 1)$ generate $W \cong C_{2^{m-v}}$. In $G_{m,v}^{\mathrm{II}} = (W \rtimes \langle y_\alpha \rangle) \rtimes \langle \tau \rangle$, we have
\[
    y_\alpha u_v y_\alpha^{-1} = u_v^\beta, \qquad \tau u_v \tau^{-1} = u_v^{-1}, \qquad \tau y_\alpha \tau^{-1} = u_v^{(1 - \beta)/2^v} y_\alpha,
\]
where $(1 - \beta)/2^v$ is odd. Exactly as in Family~I, two canonical pairs $(x_{0,\alpha}, y_\alpha)$ and $(x_{0,\alpha'}, y_{\alpha'})$ lie in the same $\Aut(G)$-orbit if and only if $\beta \equiv \beta' \pmod{2^{m-v}}$. Conjugation by $(0, -\alpha)$ maps $(x_{0,\alpha}^{-1}, y_\alpha^{-1})$ to $(x_{0,\alpha^{-1}}, y_{\alpha^{-1}})$, whose $y$-multiplier is $-\alpha = \beta^{-1}$. Hence chirality holds if and only if $\beta \not\equiv \beta^{-1} \pmod{2^{m-v}}$, which is equivalent to $v + 1 < m - v$, or $2v \le m - 2$. Since $v \ge 2$, this requires $m \ge 6$.

\medskip
\noindent\emph{Step 4: Non-self-duality, group non-isomorphism, and enumeration.}
In both families we have $|W| \ge 16$. The generators $x$ and $y$ act by conjugation on the characteristic cyclic subgroup $W = [G, G]$ as multiplication by $\alpha$ and $\beta = -\alpha^{-1}$, one of which is $\equiv 1 \pmod 4$ and the other $\equiv -1 \pmod 4$. Because $\Aut(W)$ is abelian, no automorphism of $G$ can map $x$ to $y$ or $y^{-1}$. Thus every realization is non-self-dual, even in the equivelar case $s = v$ of Family~I.

Let $\rho : G \to \Aut(W)$ denote the conjugation action on $W = [G, G]$. In Family~I, we have $|W| = 2^{m-s-1}$, $|G| = 2^{2m-s-v}$, and $|\rho(G)| = |\langle -1, \alpha \bmod 2^{m-s-1} \rangle| = 2^{m-s-v}$. These invariants uniquely recover $m = \log_2(|G|/|\rho(G)|)$, $s = m - 1 - \log_2|W|$, and $v = \log_2(2|W|/|\rho(G)|)$. In Family~II, we have $|W| = 2^{m-v}$, $|G| = 2^{2m-2v+1}$, and $|\rho(G)| = 2^{m-2v+1}$, which uniquely recover $m$ and $v$. The triples $(|G|, |W|, |\rho(G)|)$ of Family~I and Family~II can coincide only when $s = v - 1$ with $v \ge 2$. In $G_{m,v-1,v}^{\mathrm{I}}$, however, every element $(t, \gamma)$ satisfies $2 \mid t$, so any element with $\gamma \equiv -1 \pmod 4$ fixes a point by Lemma~\ref{lem:fixed-point}(a) and has order $\ord_{2^m}(\gamma) \le 2^{m-v}$. Thus every element of maximum order $2^{m-v+1}$ in $G_{m,v-1,v}^{\mathrm{I}}$ acts on $W$ via a multiplier $\equiv 1 \pmod 4$. Conversely, in $G_{m,v}^{\mathrm{II}}$, any element $(t, \gamma)$ with $\gamma \equiv 1 \pmod 4$ lies in $W \rtimes \langle y_\alpha \rangle$, so $2^v \mid t$ and $\gamma \in U_v$. By Lemma~\ref{lem:fixed-point}, its order is at most $\max(\ord_{2^m}(\gamma), 2^{m - v_2(t)}) \le 2^{m-v}$. Thus every element of maximum order $2^{m-v+1}$ in $G_{m,v}^{\mathrm{II}}$ acts on $W$ via a multiplier $\equiv -1 \pmod 4$. Hence all subgroups $G_{m,s,v}^{\mathrm{I}}$ and $G_{m,v}^{\mathrm{II}}$ across distinct admissible parameters are pairwise non-isomorphic.

In particular, let $(x, y)$ be any chiral generating pair of $G = G_{m,s,v}^{\mathrm{I}}$ or $G_{m,v}^{\mathrm{II}}$. The element $g \in \AGL(1, \Z/2^m\Z)$ from Step~1 carrying $(x, y)$ or $(y^{-1}, x^{-1})$ to a canonical pair, followed by $\psi \in \Aut(G)$ if $\varepsilon = 2^{m-1} - 1$, maps $G$ onto a canonical subgroup isomorphic to $G$. By the uniqueness just proved, this subgroup must be $G$ itself, so conjugation by $g$ belongs to $\Aut(G)$. In Family~I, there are $2^{(m-s-1) - (v+1)} = 2^{m-s-v-2}$ residues $\alpha \pmod{2^{m-s-1}}$ satisfying $v_2(\alpha - 1) = v$. Pairing $\alpha$ with $\alpha^{-1}$ yields $2^{m-s-v-3}$ isomorphism classes of type $\{2^{m-s}, 2^{m-v}\}$ and $2^{m-s-v-3}$ dual classes of type $\{2^{m-v}, 2^{m-s}\}$, giving $N_{\mathrm{iso}} = 2^{m-s-v-2}$ and $N_{\mathrm{iso,dual}} = 2^{m-s-v-3}$. In Family~II, there are $2^{(m-v) - (v+1)} = 2^{m-2v-1}$ residues $\beta \pmod{2^{m-v}}$ satisfying $v_2(\beta - 1) = v$, giving $N_{\mathrm{iso}} = 2^{m-2v-1}$ and $N_{\mathrm{iso,dual}} = 2^{m-2v-2}$.
\end{proof}

Notice that Family~I requires $m \ge 5$ and Family~II requires $m \ge 6$. Taking $s = v$ in Family~I for $2 \le v \le \lfloor (m - 3)/2 \rfloor$ and $m \ge 7$ yields equivelar non-self-dual chiral $2$-group polyhedra of type $\{2^{m-v}, 2^{m-v}\}$ and order $2^{2m-2v}$.

Comparing Theorems~\ref{thm:odd-normal}, \ref{thm:odd-all}, and~\ref{thm:two-all} with Cunningham's classification of the Schl\"afli symbols of tight chiral polyhedra \cite[Theorem~5.2]{Cunningham2018} yields the following immediate consequence.

\begin{corollary}\label{cor:tight-realization}
Subgroups of $\AGL(1, \Z/p^m\Z)$ ($p$ prime, $m \ge 2$) realize every Schl\"afli symbol of a tight chiral polyhedron of the form $\{p^a, 2p^b\}$ (or $\{2p^b, p^a\}$) with $p$ odd, $a \ge 2$, and $1 \le b \le a$, as well as every $2$-power Schl\"afli symbol $\{2^a, 2^b\}$ with $\max(a, b) \ge 5$ and $\min(a, b) \ge 3$.
\end{corollary}

\begin{proof}
For $p$ odd, $a \ge 2$, and $1 \le b \le a$, take $m = a$, $s = 0$, $r = b$ in Theorem~\ref{thm:odd-normal}(b) when $b \le a - 1$, and $m = a + 1$, $s = 1$, $r = a$ in Theorem~\ref{thm:odd-all}(b) when $b = a$. For $p = 2$, assuming without loss of generality that $a \ge b \ge 3$ with $a \ge 5$, choose any integer $m$ satisfying $\max(a, b + 2) \le m \le a + b - 3$ (which is nonempty since $b \ge 3$ and $a \ge 5$) and set $s := m - a$ and $v := m - b$; then $0 \le s \le v$, $v \ge 2$, and $s + v = 2m - a - b \le m - 3$, so Family~I of Theorem~\ref{thm:two-all}(a) realizes type $\{2^a, 2^b\}$.
\end{proof}

\section{Composite Moduli \texorpdfstring{$\AGL(1, \Z/n\Z)$}{AGL(1, Z/nZ)} and Small Realizations}\label{sec6:composite}

For an arbitrary integer $n \ge 2$ with prime-power factorization $n = \prod_{i=1}^t p_i^{m_i}$ ($p_1 < \dots < p_t$), the Chinese remainder theorem yields a canonical direct product decomposition
\[
    \AGL(1, \Z/n\Z) \cong \prod_{i=1}^t \AGL(1, \Z/p_i^{m_i}\Z).
\]
Combining our prime-power results with Goursat's lemma (the parallel product construction for chiral polyhedra \cite{BJS2011}), we determine all moduli $n \ge 2$ for which the full affine group $\AGL(1, \Z/n\Z)$ acts as the automorphism group of a chiral polyhedron.

\begin{theorem}\label{thm:composite-full}
Let $n \ge 2$ be an integer. Then $\AGL(1, \Z/n\Z)$ is isomorphic to the full automorphism group of an abstract chiral polyhedron if and only if $n$ has one of the following three forms:
\begin{enumerate}[label=\textup{(\alph*)}]
    \item $n = p^m$ for an odd prime power $p^m \ge 5$;
    \item $n = 2p^m$ for an odd prime power $p^m \ge 5$;
    \item $n = p_1^{m_1}p_2^{m_2}$ for distinct odd primes $p_1 < p_2$ satisfying $\gcd(\varphi(p_1^{m_1}), \varphi(p_2^{m_2})) = 2$.
\end{enumerate}
\end{theorem}

\begin{proof}
We first prove necessity. Suppose $G := \AGL(1, \Z/n\Z) = \langle x, y \rangle$ is the automorphism group of a chiral polyhedron, so $\tau := xy$ has order $2$. In the abelianization $G^{\mathrm{ab}} = G/[G, G]$, the images $\bar{x}$ and $\bar{y}$ generate $G^{\mathrm{ab}}$ and satisfy $\bar{y} = \bar{x}^{-1}\bar{\tau}$ with $\bar{\tau}^2 = 1$. Hence $G^{\mathrm{ab}} = \langle \bar{x}, \bar{\tau} \rangle$ is a finite quotient of $\Z \times C_2$, and is therefore isomorphic to $C_M$ or $C_M \times C_2$ for some $M \ge 1$. In particular, the $2$-rank of $G^{\mathrm{ab}}$ is at most $2$.

For each prime-power factor $G_i := \AGL(1, \Z/p_i^{m_i}\Z)$, Lemma~\ref{lem:odd-aut} gives $G_i^{\mathrm{ab}} \cong (\Z/p_i^{m_i}\Z)^\times \cong C_{\varphi(p_i^{m_i})}$ of even order and $2$-rank $1$ when $p_i$ is odd. When $p_i = 2$, we have $G_i^{\mathrm{ab}} \cong C_2$ for $m_i = 1$, $G_i^{\mathrm{ab}} \cong C_2^2$ for $m_i = 2$ since $G_i \cong D_8$, and $2$-rank $3$ for $m_i \ge 3$ by Proposition~\ref{prop:two-full}. Because $G^{\mathrm{ab}} \cong \prod_{i=1}^t G_i^{\mathrm{ab}}$ has $2$-rank at most $2$, the integer $n$ cannot be divisible by $8$, by $4p$ for any odd prime $p$, by $2p_1p_2$, or by $p_1p_2p_3$ for distinct odd primes $p_j$. Among the remaining moduli, $n \in \{2, 3, 4\}$ fail by Corollary~\ref{cor:odd-full} and Proposition~\ref{prop:two-full}, and $n = 6$ fails because $\AGL(1, \Z/6\Z) \cong C_2 \times S_3 \cong D_{12}$ is dihedral. Finally, when $n = p_1^{m_1}p_2^{m_2}$ with distinct odd primes $p_1 < p_2$, the invariant factors of $G^{\mathrm{ab}} \cong C_{\varphi(p_1^{m_1})} \times C_{\varphi(p_2^{m_2})}$ are $\gcd(\varphi(p_1^{m_1}), \varphi(p_2^{m_2}))$ and $\lcm(\varphi(p_1^{m_1}), \varphi(p_2^{m_2}))$. Since both $\varphi(p_i^{m_i})$ are even, $G^{\mathrm{ab}}$ is a quotient of $\Z \times C_2$ if and only if $\gcd(\varphi(p_1^{m_1}), \varphi(p_2^{m_2})) = 2$.

We now prove sufficiency. Case~(a) is Corollary~\ref{cor:odd-full}.

For Case~(b), write $G = C_2 \times G_0$ with $C_2$ written additively and $G_0 = \AGL(1, \Z/p^m\Z)$ for an odd prime power $p^m \ge 5$. Since $G_0^{\mathrm{ab}} \cong C_{\varphi(p^m)}$ is cyclic of even order, $G_0$ has a unique subgroup $K_0$ of index $2$. Choose a chiral generating pair $(x_0, y_0)$ of $G_0$ from Corollary~\ref{cor:odd-full}. Passing to $(y_0^{-1}, x_0^{-1})$ if necessary, we may assume $y_0 \notin K_0$. Set $x := (1, x_0)$ and $y := (0, y_0)$ in $C_2 \times G_0$. Then $\ord(x), \ord(y) \ge 3$, $\ord(xy) = \ord((1, x_0y_0)) = 2$, and $\langle x \rangle \cap \langle y \rangle = \{1\}$ because $\langle 1 \rangle \cap \langle 0 \rangle = \{0\}$ in $C_2$ and $\langle x_0 \rangle \cap \langle y_0 \rangle = \{1\}$ in $G_0$. Under the projection to $C_2 \times (G_0/K_0) \cong C_2 \times C_2$, the element $y$ maps to $(0, 1)$, which lies outside the diagonal subgroup. Since $G_0/K_0$ is the unique quotient of $G_0$ of order $2$, Goursat's lemma implies $\langle x, y \rangle = C_2 \times G_0 = G$. Moreover, $[G, G] = \{0\} \times T_0 \cong C_{p^m}$ is characteristic in $G$, and conjugation by $x$ acts on $[G, G]$ as multiplication by $\pi_0(x_0) \in (\Z/p^m\Z)^\times \setminus \{1, -1\}$. Any $\tau \in \Aut(G)$ with $\tau(x) = x^{-1}$ would force $\pi_0(x_0) = \pi_0(x_0)^{-1}$, a contradiction. Thus $\mathcal{P}(G; x, y)$ is chiral.

For Case~(c), write $G = \AGL(1, \Z/q_1\Z) \times \AGL(1, \Z/q_2\Z)$ where $\{q_1, q_2\} = \{p_1^{m_1}, p_2^{m_2}\}$. Since $\gcd(\varphi(q_1), \varphi(q_2)) = 2$ and at most one of $q_1$ and $q_2$ can equal $3$, where $\varphi(3) = 2 \equiv 2 \pmod 4$, we may assume after relabeling the two factors that $\varphi(q_1) \equiv 2 \pmod 4$ and $q_2 \ge 5$. Put $G_i := \AGL(1, \Z/q_i\Z)$ and let $K_i \trianglelefteq G_i$ be its unique subgroup of index $2$.
\begin{itemize}[leftmargin=2em]
    \item In $G_1$: if $q_1 = 3$, then $G_1 \cong S_3$, and we take $x_1 := (1, 1) \in K_1$ of order $3$ and $y_1 := (0, -1) \notin K_1$ of order $2$. If $q_1 \ge 5$, we take a canonical chiral generating pair $(x_1, y_1) = ((1, \alpha_1), (0, -\alpha_1^{-1}))$ of $G_1$ from Theorem~\ref{thm:odd-normal} with $\ord(\alpha_1) = \varphi(q_1)/2$ odd, so that $x_1 \in K_1$ and $y_1 \notin K_1$.
    \item In $G_2$: choose a chiral generating pair $(x_2, y_2)$ of $G_2$ from Corollary~\ref{cor:odd-full}. Passing to $(y_2^{-1}, x_2^{-1})$ if necessary, we may assume $x_2 \notin K_2$.
\end{itemize}
Set $x := (x_1, x_2)$ and $y := (y_1, y_2)$ in $G_1 \times G_2$. Then $\ord(x), \ord(y) \ge 3$, $\ord(xy) = 2$, and $\langle x \rangle \cap \langle y \rangle = \{1\}$ since both $\langle x_1 \rangle \cap \langle y_1 \rangle = \{1\}$ and $\langle x_2 \rangle \cap \langle y_2 \rangle = \{1\}$ hold. Every non-abelian quotient of $G_i$ has derived subgroup a nontrivial $p$-group for the prime dividing $q_i$, so $G_1$ and $G_2$ share no non-abelian quotient. Their largest common abelian quotient is $C_{\gcd(\varphi(q_1), \varphi(q_2))} = C_2 \cong G_1/K_1 \cong G_2/K_2$. Under projection to $(G_1/K_1) \times (G_2/K_2)$, the element $x$ maps to $(0, 1)$, avoiding the graph of the unique isomorphism $G_1/K_1 \xrightarrow{\sim} G_2/K_2$. Hence $\langle x, y \rangle = G_1 \times G_2 = G$ by Goursat's lemma. Finally, $[G, G] = T_1 \times T_2 \cong C_{q_1} \times C_{q_2}$, so its Sylow subgroup $T_2 \cong C_{q_2}$ is characteristic in $G$. Any $\tau \in \Aut(G)$ with $\tau(x) = x^{-1}$ forces $\pi_2(x_2) = \pi_2(x_2)^{-1}$ in $(\Z/q_2\Z)^\times$, contradicting $\pi_2(x_2) \notin \{1, -1\}$. Thus $\mathcal{P}(G; x, y)$ is chiral.
\end{proof}

\subsection{Genus formulas and small realizations}\label{subsec6.1:tables}

Substituting the group orders and Schl\"afli types from Theorems~\ref{thm:odd-normal}, \ref{thm:odd-all}, and~\ref{thm:two-all} into \eqref{eq:genus} yields explicit carrier-surface genera for each family:
\begin{itemize}[leftmargin=2em]
    \item For odd $p$ and $k \ge 2$ ($s = 0$, $|G| = 2kp^{m+r}$):
    \[
        g(\mathcal{P}) = \begin{cases}
            1 + \dfrac{1}{2}p^m(kp^r - 2) & \text{if } k \text{ is even}, \\[6pt]
            1 + \dfrac{1}{2}p^m(kp^r - 3) & \text{if } k \text{ is odd}.
        \end{cases}
    \]
    \item For odd $p$, $k = 1$, and $0 \le s < r \le \min\{m - s,m-1\}$ ($|G| = 2p^{m-s+r}$, types $\{p^{m-s}, 2p^r\}$ and $\{2p^r, p^{m-s}\}$):
    \[
        g(\mathcal{P}) = 1 + \frac{1}{2}\big(p^{m-s+r} - 2p^r - p^{m-s}\big).
    \]
    \item For $p = 2$, Family~I ($0 \le s \le v$, $s + v \le m - 3$, $|G| = 2^{2m-s-v}$, types $\{2^{m-s}, 2^{m-v}\}$ and $\{2^{m-v}, 2^{m-s}\}$):
    \[
        g(\mathcal{P}) = 1 + 2^{2m-s-v-2} - 2^{m-v-1} - 2^{m-s-1}.
    \]
    \item For $p = 2$, Family~II ($s = 0$, $2v \le m - 2$, $|G| = 2^{2m-2v+1}$, types $\{2^{m-v+1}, 2^{m-v}\}$ and $\{2^{m-v}, 2^{m-v+1}\}$):
    \[
        g(\mathcal{P}) = 1 + 2^{2m-2v-1} - 3 \cdot 2^{m-v-1}.
    \]
\end{itemize}

Table~\ref{tab:odd-small} lists representative chiral realizations in $\AGL(1, \Z/p^m\Z)$ for small odd prime powers $p^m$ ($m \ge 2$), illustrating normal and non-centerless subgroups, where ISD and NSD denote improper self-duality and non-self-duality, respectively. Each non-equivelar row represents the listed type together with its dual. Table~\ref{tab:two-small} records all chiral $2$-group realizations in $\AGL(1, \Z/2^m\Z)$ for $5 \le m \le 7$.

\begin{table}[!htbp]
\centering
\caption{Representative chiral realizations $G_{s,k,r} = (p^s\Z/p^m\Z) \rtimes C_{2kp^r} \le \AGL(1, \Z/p^m\Z)$ for small odd prime powers $p^m$ ($m \ge 2$).}\label{tab:odd-small}
\small
\begin{tabular}{@{}cccccccccc@{}}
\toprule
$p^m$ & $(s, k, r)$ & $|G|$ & $|Z(G)|$ & Type & Tight & Duality & Genus $g(\mathcal{P})$ & $N_{\mathrm{iso}}$ & $N_{\mathrm{iso,dual}}$ \\
\midrule
$3^2 = 9$   & $(0, 1, 1)$ & $54$   & $1$ & $\{9, 6\}$    & Yes & NSD & $7$   & $2$  & $1$ \\
$3^3 = 27$  & $(0, 1, 1)$ & $162$  & $1$ & $\{27, 6\}$   & Yes & NSD & $25$  & $2$  & $1$ \\
$3^3 = 27$  & $(1, 1, 2)$ & $162$  & $3$ & $\{9, 18\}$   & Yes & NSD & $28$  & $2$  & $1$ \\
$3^3 = 27$  & $(0, 1, 2)$ & $486$  & $1$ & $\{27, 18\}$  & Yes & NSD & $100$ & $6$  & $3$ \\
$5^2 = 25$  & $(0, 2, 0)$ & $100$  & $1$ & $\{4, 4\}$    & No  & ISD & $1$   & $1$  & $1$ \\
$5^2 = 25$  & $(0, 1, 1)$ & $250$  & $1$ & $\{25, 10\}$  & Yes & NSD & $46$  & $4$  & $2$ \\
$5^2 = 25$  & $(0, 2, 1)$ & $500$  & $1$ & $\{20, 20\}$  & No  & NSD & $101$ & $4$  & $2$ \\
$5^3 = 125$ & $(0, 1, 1)$ & $1250$ & $1$ & $\{125, 10\}$ & Yes & NSD & $246$ & $4$  & $2$ \\
$5^3 = 125$ & $(1, 1, 2)$ & $1250$ & $5$ & $\{25, 50\}$  & Yes & NSD & $276$ & $4$  & $2$ \\
$7^2 = 49$  & $(0, 3, 0)$ & $294$  & $1$ & $\{3, 6\}$    & No  & NSD & $1$   & $2$  & $1$ \\
$7^2 = 49$  & $(0, 1, 1)$ & $686$  & $1$ & $\{49, 14\}$  & Yes & NSD & $141$ & $6$  & $3$ \\
$7^2 = 49$  & $(0, 3, 1)$ & $2058$ & $1$ & $\{21, 42\}$  & No  & NSD & $442$ & $12$ & $6$ \\
\bottomrule
\end{tabular}
\end{table}

\begin{table}[!htbp]
\centering
\caption{All chiral $2$-group realizations in $\AGL(1, \Z/2^m\Z)$ for $5 \le m \le 7$.}\label{tab:two-small}
\small
\begin{tabular}{@{}ccccccccc@{}}
\toprule
$m$ & Family & $(s, v)$ & $|G|$ & $|[G, G]|$ & Type & Genus $g(\mathcal{P})$ & $N_{\mathrm{iso}}$ & $N_{\mathrm{iso,dual}}$ \\
\midrule
$5$ & I  & $(0, 2)$ & $256$  & $16$ & $\{32, 8\}$   & $45$  & $2$ & $1$ \\
$6$ & I  & $(0, 2)$ & $1024$ & $32$ & $\{64, 16\}$  & $217$ & $4$ & $2$ \\
$6$ & I  & $(0, 3)$ & $512$  & $32$ & $\{64, 8\}$   & $93$  & $2$ & $1$ \\
$6$ & I  & $(1, 2)$ & $512$  & $16$ & $\{32, 16\}$  & $105$ & $2$ & $1$ \\
$6$ & II & $(0, 2)$ & $512$  & $16$ & $\{32, 16\}$  & $105$ & $2$ & $1$ \\
$7$ & I  & $(0, 2)$ & $4096$ & $64$ & $\{128, 32\}$ & $945$ & $8$ & $4$ \\
$7$ & I  & $(0, 3)$ & $2048$ & $64$ & $\{128, 16\}$ & $441$ & $4$ & $2$ \\
$7$ & I  & $(0, 4)$ & $1024$ & $64$ & $\{128, 8\}$  & $189$ & $2$ & $1$ \\
$7$ & I  & $(1, 2)$ & $2048$ & $32$ & $\{64, 32\}$  & $465$ & $4$ & $2$ \\
$7$ & I  & $(1, 3)$ & $1024$ & $32$ & $\{64, 16\}$  & $217$ & $2$ & $1$ \\
$7$ & I  & $(2, 2)$ & $1024$ & $16$ & $\{32, 32\}$  & $225$ & $2$ & $1$ \\
$7$ & II & $(0, 2)$ & $2048$ & $32$ & $\{64, 32\}$  & $465$ & $4$ & $2$ \\
\bottomrule
\end{tabular}
\end{table}

\FloatBarrier

\begin{remark}\label{rem:galois-rings}
Taken together, the finite-field classification of \cite{Shen2026} and the residue-ring classification of this paper account for nearly all small metabelian chiral polyhedron groups in Conder's census \cite{ConderCensus}, including direct-product groups such as $\AGL(1, \Z/10\Z)$, $\AGL(1, \Z/14\Z)$, $\AGL(1, \Z/15\Z)$, and $\AGL(1, \Z/18\Z)$ covered by Theorem~\ref{thm:composite-full}. The remaining small metabelian one-dimensional affine examples, such as $\AGL(1, \GR(4, 2)) \cong C_4^2 \rtimes (C_2 \times C_6)$ of order $192$ and type $\{6, 6\}$ over the Galois ring $\GR(4, 2)$, or quotients of Gaussian and Eisenstein integer rings, point naturally toward a unified study of chiral polyhedra from $\AGL(1, R)$ over general finite local principal ideal rings and Galois rings $\GR(p^m, e)$. We leave this for future work.
\end{remark}

\section*{Acknowledgments}

The author would like to thank Wei-Juan Zhang for helpful discussions on this topic.
\section*{Declarations}

\noindent\textbf{Funding.} The author declares that no funds, grants, or other support were received during the preparation of this manuscript.

\smallskip
\noindent\textbf{Conflict of interest.} The author has no relevant financial or non-financial interests to disclose, and declares no conflict of interest.

\smallskip
\noindent\textbf{Data availability.} Data sharing is not applicable to this article as no datasets were generated or analyzed during the current study.

\smallskip
\noindent\textbf{Use of AI tools.} During the preparation of this manuscript, the author used generative AI tools for language polishing and assisting with computational verification scripts. The author reviewed, verified, and edited all mathematical arguments, calculations, and references, and takes full responsibility for the content of the manuscript.

\bibliographystyle{plain}
\bibliography{ref}

\end{document}